\documentclass[12pt, reqno]{amsart}
\usepackage{amssymb, mathrsfs}
\usepackage{latexsym}
\usepackage{amsmath}
\usepackage{amsthm}
\usepackage{amsfonts}
\usepackage{dsfont, upgreek}
\usepackage{mathtools}
\usepackage{epsfig}
\usepackage{cite}
\usepackage{amscd}
\usepackage{graphicx}
\usepackage{tikz-cd}
\usepackage{enumitem}
\setlist[enumerate]{itemsep=0.5ex}

\usepackage{stmaryrd}

\usepackage{color}
\usepackage{tikz}
\usetikzlibrary{patterns}

\usepackage[left=1.4in,right=1.4in,top=1.2in,bottom=1.2in]{geometry}

\usepackage{tikz}
\usetikzlibrary{decorations.markings}
\usetikzlibrary{arrows.meta}

\usepackage{extarrows}

\usepackage{adjustbox}
\usepackage{pgfplots}
\usepgfplotslibrary{colormaps}
\usepackage{slashed}

\usepackage[colorlinks=true,linkcolor=blue,citecolor=blue]{hyperref}

\usepackage[colorinlistoftodos,prependcaption,textsize=tiny]{todonotes}  

\usepackage[all,cmtip]{xy}
\theoremstyle{plain}
\newtheorem{theorem}{Theorem}[section]
\newtheorem{proposition}[theorem]{Proposition}
\newtheorem{lemma}[theorem]{Lemma}
\newtheorem{corollary}[theorem]{Corollary}

\newtheorem{conjecture}[theorem]{Conjecture}

\theoremstyle{definition} 
\newtheorem{definition}[theorem]{Definition}

\newtheorem*{claim*}{Claim}

\theoremstyle{remark} 
\newtheorem{remark}[theorem]{Remark}

\numberwithin{equation}{section}

\newcommand{\Sc}{\mathrm{Sc}}

\newcommand{\sys}{\operatorname{sys}}

\newcommand{\dist}{\mathrm{dist}}

\newcommand{\R}{\mathbb{R}}
\newcommand{\tr}{\mathrm{tr}}

\newcommand{\supp}{\mathrm{supp}}

\newcommand{\Z}{\mathbb{Z}}

\newcommand{\sph}{\mathbb{S}}

\newcommand{\second}{\mathrm{II}}

\newcommand{\interior}[1]{%
	{\kern0pt#1}^{\mathrm{\,o}}%
}

\makeatletter
\let\save@mathaccent\mathaccent
\newcommand*\if@single[3]{%
	\setbox0\hbox{${\mathaccent"0362{#1}}^H$}%
	\setbox2\hbox{${\mathaccent"0362{\kern0pt#1}}^H$}%
	\ifdim\ht0=\ht2 #3\else #2\fi
}
\newcommand*\rel@kern[1]{\kern#1\dimexpr\macc@kerna}
\newcommand*\wideaccent[2]{\@ifnextchar^{{\wide@accent{#1}{#2}{0}}}{\wide@accent{#1}{#2}{1}}}
\newcommand*\wide@accent[3]{\if@single{#2}{\wide@accent@{#1}{#2}{#3}{1}}{\wide@accent@{#1}{#2}{#3}{2}}}
\newcommand*\wide@accent@[4]{%
	\begingroup
	\def\mathaccent##1##2{%
		\let\mathaccent\save@mathaccent
		\if#42 \let\macc@nucleus\first@char \fi
		\setbox\z@\hbox{$\macc@style{\macc@nucleus}_{}$}%
		\setbox\tw@\hbox{$\macc@style{\macc@nucleus}{}_{}$}%
		\dimen@\wd\tw@
		\advance\dimen@-\wd\z@
		\divide\dimen@ 3
		\@tempdima\wd\tw@
		\advance\@tempdima-\scriptspace
		\divide\@tempdima 10
		\advance\dimen@-\@tempdima
		\ifdim\dimen@>\z@ \dimen@0pt\fi
		\rel@kern{0.6}\kern-\dimen@
		\if#41
		#1{\rel@kern{-0.6}\kern\dimen@\macc@nucleus\rel@kern{0.4}\kern\dimen@}%
		\advance\dimen@0.4\dimexpr\macc@kerna
		\let\final@kern#3%
		\ifdim\dimen@<\z@ \let\final@kern1\fi
		\if\final@kern1 \kern-\dimen@\fi
		\else
		#1{\rel@kern{-0.6}\kern\dimen@#2}%
		\fi
	}%
	\macc@depth\@ne
	\let\math@bgroup\@empty \let\math@egroup\macc@set@skewchar
	\mathsurround\z@ \frozen@everymath{\mathgroup\macc@group\relax}%
	\macc@set@skewchar\relax
	\let\mathaccentV\macc@nested@a
	\if#41
	\macc@nested@a\relax111{#2}%
	\else
	\def\gobble@till@marker##1\endmarker{}%
	\futurelet\first@char\gobble@till@marker#2\endmarker
	\ifcat\noexpand\first@char A\else
	\def\first@char{}%
	\fi
	\macc@nested@a\relax111{\first@char}%
	\fi
	\endgroup
}
\makeatother

\newcommand\overbar{\wideaccent\overline}

\makeatletter
\newcommand*{\transpose}{%
	{\mathpalette\@transpose{}}%
}
\newcommand*{\@transpose}[2]{%
	\raisebox{\depth}{$\m@th#1\intercal$}%
}
\makeatother

\begin{document}
\title{Dihedral rigidity and $2$-systolic inequality without spin}

\author{Jinmin Wang}
\address[Jinmin Wang]{Institute of Mathematics, Chinese Academy of Sciences}
\email{jinmin@amss.ac.cn}
\thanks{The first author is partially supported by NSFC 12501169.}

\author{Zhizhang Xie}
\address[Zhizhang Xie]{Department of Mathematics, Texas A\&M University}
\email{xie@tamu.edu}
\thanks{}

\begin{abstract}
In this paper, we prove Gromov's dihedral rigidity conjecture, and $2$-systolic inequality conjecture for manifolds with polyhedral boundary, with no  spin assumption. The proofs use the capillary hypersurfaces method. 
\end{abstract}
\maketitle

\section{Introduction}
The main goal of this paper is to prove Gromov's dihedral rigidity conjecture and Gromov's $2$-systolic inequality conjecture for polyhedral manifolds in all dimensions, without spin assumption.

Gromov proposed the following dihedral rigidity conjecture for convex Euclidean polyhedra
 \cite[\S2.2]{GromovPlateau} \cite[\S3.18]{Gromov_four_lectures}.

\begin{conjecture}\label{conj:dihedral-rigidity}
Let $(P,g_{eu})$ be a convex Euclidean polyhedron, and let $g$ be a
polyhedral metric on $P$. Suppose that
\begin{enumerate}
    \item $g$ has nonnegative scalar curvature,
    \item every codimension-one face of $P$ has nonnegative mean curvature
    with respect to $g$, and
    \item along each codimension-two face, the dihedral angle of $(P,g)$
    is at most the corresponding dihedral angle of $(P,g_{eu})$.
\end{enumerate}
Then $(P,g)$ is a convex Euclidean polyhedron locally isometric to
$(P,g_{eu})$.
\end{conjecture}

More generally, we have the following stronger version of Gromov's dihedral rigidity conjecture
that compares a general Riemannian polyhedral manifold $(M,g)$ with the
convex Euclidean polyhedron $(P,g_{eu})$.

\begin{conjecture}\label{conj:general-dihedral-rigidity}
Let $(M^n,g)$ be a compact, connected, oriented Riemannian polyhedral
manifold, and let $(P,g_{eu})$ be a  convex Euclidean polyhedron
of dimension $n$. Suppose that $f\colon (M,\partial M)\to(P,\partial P)$
is a polyhedral map of nonzero degree. Assume that 
\begin{enumerate}
\item  the scalar curvature $\Sc(g)$ of $g$ satisfies $\Sc(g)\geq 0$, 
\item for every codimension one face $F_i$ of $M$, its mean curvature satisfies $H_g(F_i)\geq 0$, 
\item for on each codimension two face $F_{ij} \subseteq F_i\cap F_j$ of $M$, its diheral angle satisfies  
\[
    \theta_{ij}(g)_x\leq \theta_{ij}(g_{eu})_{f(x)}    \qquad \textup{for all } x\in F_{ij},
\]
where $\theta_{ij}(g_{eu})_{f(x)}$ is the corresponding dihedral angle at $f(x)$. 
\end{enumerate}
Then $(M,g)$ is a convex Euclidean polyhedron locally isometric to
$(P,g_{eu})$.
\end{conjecture}

The precise definitions of polyehdral manifolds and polyhedral maps are given in Definitions~\ref{def:polyhedralManifoldGeneral} and~\ref{def:polyhedralMap}.
Li proved a special case of Conjecture~\ref{conj:general-dihedral-rigidity} when $P$ is an Euclidean prism of dimension $\leq 7$ \cite{Li_n_prisms}.
Wang--Xie--Yu proved Conjecture \ref{conj:dihedral-rigidity}, and 
Conjecture~\ref{conj:general-dihedral-rigidity}  when $M$ is spin, by establishing an index
theorem for Dirac operators on polyhedral manifolds
\cite{Wang:2021tq,Wang:2022vf}. For a survey of the three-dimensional
case, see \cite{WangXieYu26}.  Following the idea of smoothing polyhedral boundaries proposed by Gromov
in \cite[\S11.3]{GromovMetricInequalities}, Brendle gave a different
proof of Conjecture~\ref{conj:dihedral-rigidity}, under an additional matching
angle hypothesis\footnote{At each boundary point, the  matching
angle hypothesis assumes the angle between every pair of incident facet normals agrees with
the corresponding Euclidean angle. This includes pairs of faces whose
intersection has codimension greater than two. } \cite{MR4689374}. Bi later removed this hypothesis by refining the smoothing procedure
\cite{Bi26}. Near a face of codimension at least three, a crucial step in
Bi's construction is to deform the normals of all incident codimension one faces to a
common vector along prescribed paths.  Such a deformation already appeared in the index-theoretic proof of
Wang--Xie--Yu \cite{Wang:2021tq}, where it was a key step in the
deformation argument used to establish the index theorem.

In this paper, our first main result is to prove Conjecture \ref{conj:general-dihedral-rigidity} in full generality, without spin assumption. 

   \begin{theorem}\label{thm:dihedralRigidity}
	Let $(P,g_{eu})$ be a convex Euclidean polyhedron in $\R^n$. Let $(M^n,g)$ be a compact connected polyhedral manifold and $f\colon M\to P$ a polyhedral map of nonzero degree. Suppose that $\Sc(g)\geq 0$, $H_g(F_i)\geq 0$ on each codimension one face $F_i$ of $M$, and on each codimension two face $F_{ij} \subseteq F_i\cap F_j$, 
	\[
	\theta_{ij}(g)_x\leq \theta_{ij}(g_{eu})_{f(x)}.
	\]
	Then $(M,g)$ is a convex Euclidean polyhedron  locally isometric to $(P,g_{eu})$.
\end{theorem}

Our second main result concerns Gromov's conjecture on the
$2$-systolic inequality for polyhedral manifolds. Here recall that, for a compact polyhedral Riemannian manifold $(M,g)$,  its $\pi_2$-systole is defined as 
\begin{equation}
		\sys_{2,\pi}(M,g)=\inf\{\textup{Area}(\sph^2,f^*g):f\colon \sph^2\to M\textup{ is  non-zero in } \pi_2(M)\}.
	\end{equation}
Its $H_2$-systole is defined as
\begin{equation}
    \sys_{2,H}(M,g)
    = \inf\bigl\{\textup{Area}_g(\Sigma)
    : [\Sigma]\ne 0 \text{ in } H_2(M;\Z)\bigr\}.
\end{equation}
We write $\sys_2(M, g)$ when a statement holds for both $\sys_{2,\pi}(M,g)$ and $\sys_{2,H}(M,g)$. The model case of Gromov's conjecture on the
$2$-systolic inequality  is
$\sph^2\times P$, where $P$ is a convex Euclidean polyhedron.
More precisely, for $\sigma>0$, the product metric of the round sphere of
radius $\sqrt{2/\sigma}$ and $P$ has scalar curvature $\sigma$,
and has  $2$-systole equal to $8\pi/\sigma$. Gromov \cite{GromovGNOSC26} conjectured that
the $2$-systole of the model case gives a sharp upper bound for the $2$-systole for metrics on $\sph^2\times P$, with respect to the corresponding scalar curvature lower bound, mean curvature lower bound and dihedral angle upper bound. Namely, if
$g$ is a Riemannian metric on $\sph^2\times P$ with scalar curvature
at least $\sigma$, nonnegative mean curvature on each codimension one  face,
and dihedral angles no greater than the corresponding dihedral angles
of $P$, then
\[
    \sys_2(\sph^2\times P,g)\leq \frac{8\pi}{\sigma}.
\]
We proved the dimension two  case in \cite{WangXie26}.

The $2$-systolic inequalities under scalar curvature assumptions have been
extensively studied in the literature. For three-dimensional manifolds,
Bray--Brendle--Eichmair--Neves \cite{BBEN10} studied the least area of
embedded projective planes, and Bray--Brendle--Neves \cite{BBA10} studied
the least area of homotopically nontrivial $2$-spheres. Xu \cite{Xu25}
established a topological gap for $3$-manifolds that are not covered by
$\sph^2\times\sph^1$, and He--Li \cite{HeLi26} proved a relative
$\pi_2$-systolic inequality for three-dimensional prisms. In higher
dimensions, Zhu \cite{Zhu20,Zhu23} obtained sharp $2$-systolic estimates
for nontrivial $2$-spheres in manifolds modeled on $\sph^2\times\mathbb T^n$,
and Orikasa \cite{Orikasa}, Stryker \cite{Stryker},
Cecchini--Hirsch--Zeidler \cite{CHZ26}, and Kumar \cite{Kumar26} studied
stable systolic inequalities using Dirac-operator methods.

Our second main theorem establishes Gromov's conjectured $2$-systolic
inequality in all dimensions and characterizes the case of equality.

\begin{theorem}\label{thm:2systole}
	Let $(P^{n-2},g_{eu})$ be an $(n-2)$-dimensional convex Euclidean polyhedron.
    Let $(M^n,g)$ be a compact connected polyhedral manifold, and $f\colon M\to P$ a polyhedral map, such that $[f^{-1}(p)]\ne 0$ in $H_2(M;\mathbb Q)$ for a generic point $p\in P$. Suppose that there exists $\sigma >0$ such that $\Sc(g)\geq \sigma$, $H_g(F_i)\geq 0$ on each codimension one face $F_i$ of $M$, and on each codimension two face $F_{ij} \subseteq F_i\cap F_j$, 
	\[
	\theta_{ij}(g)_x\leq \theta_{ij}(g_{eu})_{f(x)}.
	\]
	Then we have 
	\[
	\operatorname{sys}_2(M,g)\leq\frac{8\pi}{\sigma}.
	\]
	Equality holds if and only if $(M,g)$ is the Riemannian product of a round sphere of radius $\sqrt{2/\sigma}$ and a convex Euclidean polyhedron that is locally isometric to $(P,g_{eu})$.
\end{theorem}

The proof for both Theorem \ref{thm:dihedralRigidity} and Theorem \ref{thm:2systole} uses  capillary minimal hypersurfaces. Both proofs have three key steps.

\emph{Step 1: Smoothing}. We adapt Bi's smoothing construction
\cite{Bi26} to reduce the metric inequalities on polyhedral manifolds
to a spectral inequality on manifolds with smooth boundary. Gromov
first proposed this approach in \cite{Gromov_four_lectures}, and
Brendle \cite{Brendle} later adapted it in his work on Gromov's
dihedral rigidity conjecture under the additional matching angle
hypothesis. In earlier work \cite{WangXie26}, we gave a smoothing construction
near codimension-two faces. As the corner is rounded, the outward
normal turns through the exterior angle. By the dihedral angle
comparison, this angle is at least as large as the angle between the
corresponding normals of the target model space. This explains how the mean curvature of the rounded boundary controls the derivative of a resulting map to some Euclidean disk. When codimension is higher than two, we adapt Bi's smoothing consturction  \cite{Bi26} (see Section \ref{sec:smoothing}). Near a face of codimension at least three, a crucial step in
Bi's construction is to deform the normals of all incident codimension one faces to a
common vector along prescribed paths.  Such a deformation already appeared in the index-theoretic proof of
Wang--Xie--Yu \cite{Wang:2021tq}, where it was a key step in the
deformation argument used to establish the index theorem. See Lemma \ref{lemma:sphericalPath} below.

\emph{Step 2: Dimension reduction.} After smoothing, both main theorems
reduce to results for manifolds with smooth boundary. Theorem \ref{thm:dihedralRigidity} reduces to \cite[Theorem 2.1]{WWXZ26}, and Theorem \ref{thm:2systole} reduces to Theorem \ref{thm:2sys-ball}.
Both results are proved by dimension
reduction using capillary $\mu$-bubbles. The approach we take is largely motivated by the work of Wang--Wang--Zhu \cite{WangWangZhu} for dimension $\leq 4$, and Wang--Wang--Xie--Zhu \cite{WWXZ26} for arbitrary dimensions. The latter use conformal blow-up to handle
possible singularities of capillary $\mu$-bubbles. In particular, to prove Theorem \ref{thm:2sys-ball}, we adapt the dimension reduction argument in \cite{WWXZ26} to keep track of the scalar curvature lower bound
$\sigma$ at each step. Finally at dimension two, the systolic inequality follows from the Gauss--Bonnet.

\emph{Step 3: Rigidity.} The first two steps prove the extremality
statement in Theorem~\ref{thm:dihedralRigidity} and the $2$-systolic
inequality in Theorem~\ref{thm:2systole}. To prove rigidity in each
case, we first vary the metric. This shows that the Ricci curvature
is nonnegative, each boundary face is totally geodesic, and each
dihedral angle equals the corresponding dihedral angle of the target model space. We then construct harmonic coordinates\footnote{For the $2$-systole inequality problem, these harmonic coordinates are only constructed in the Euclidean directions.}
by prescribing Neumann boundary data. The  compatibility condition of the Neumann boundary data 
requires that the prescribed normal derivative have zero integral over
the boundary. By the Bochner formula, this condition follows from a
codimension-two identity~\eqref{eq:angleSum}, which we prove by varying
the boundary map and the smoothing simultaneously. The resulting
harmonic coordinate functions have vanishing Hessians, which proves
both the corresponding rigidity statement for both main theorems.

	The paper is organized as follows. Section~\ref{sec:preliminaries}
reviews the class of polyhedral manifolds considered here, and
Section~\ref{sec:smoothing} describes the smoothing construction.
In Section~\ref{sec:dihedral}, we prove Theorem~\ref{thm:dihedralRigidity}.
The extremality statement follows directly from the smoothing construction
and \cite[Theorem~2.1]{WWXZ26}. We prove rigidity by a variational argument. In Section~\ref{sec:2systole}, we prove Theorem~\ref{thm:2systole}.
Using the smoothing construction and weighted scalar curvature, we
reduce the systolic bound to the $2$-systolic inequality for manifolds
with smooth boundary stated in Theorem~\ref{thm:2sys-ball}. Since the
proof of Theorem~\ref{thm:2sys-ball} follows the same dimension reduction argument
in \cite{WWXZ26}, we sketch only the main steps.

\subsection*{AI declaration.} The mathematical ideas, theorem formulations, proofs, and writing in this manuscript were developed entirely by the authors. During the preparation of this work, the authors used GPT 6-Astra to assist with symbolic computations and language editing. The authors independently verified all computational outputs and take full responsibility for the accuracy and integrity of the manuscript.

\section{Preliminaries}\label{sec:preliminaries}
In this section, we review the definitions of polyhedral manifolds and polyhedral maps. 

We define polyhedral manifolds and their faces by induction on
dimension.
\begin{definition}\label{def:polyhedralManifoldGeneral}
 A zero-dimensional polyhedral manifold is a disjoint union of points.

Suppose that $(n-1)$-dimensional polyhedral manifolds and their
faces have been defined. Let $M^\dagger$ be a smooth $n$-manifold
without boundary, and let $M\subset M^\dagger$ be a topological
$n$-manifold with boundary in the subspace topology. Suppose that
$\partial M$ is equipped with a locally finite decomposition
\begin{equation}\label{eq:face-decomposition}
	 \partial M=\bigcup_{i\in I}F_i.
\end{equation}
We call the $F_i$ the codimension-one faces of $M$. For
$2\leq k\leq n$, the codimension-$k$ faces of $M$ are precisely
the codimension-$(k-1)$ faces of the $F_i$.

We say that $M$ is a \emph{polyhedral manifold} if the decomposition \eqref{eq:face-decomposition}
satisfies the following conditions.
\begin{enumerate}
    \item Each $F_i$ is closed in $M$, connected, and locally an
    $(n-1)$-dimensional polyhedral manifold in a smooth embedded
    hypersurface $H_i$ of $M^\dagger$.

    \item For any $i\ne j$, the intersection $F_i\cap F_j$ is a
    union of common boundary faces of $F_i$ and $F_j$.

    \item If $F_i$ and $F_j$ share a codimension-two face $E$ of
    $M$, the corresponding hypersurfaces $H_i$ and $H_j$ intersect
    transversely at every point of $E$.
\end{enumerate}
Given a Riemannian metric $g$ on $M^\dagger$, we call $M$ equipped with the inherited metric $g$ a \emph{Riemannian polyhedral manifold}.
\end{definition}

We are primarily interested in polyhedral manifolds satisfying the
following infinitesimal convexity condition.

\begin{definition}\label{def:polyhedralManifold}
Let $(M,g)$ be a Riemannian polyhedral manifold, and let $F_i$ and
$F_j$ be two codimension-one faces sharing a codimension-two face $E$.
For every $x\in E$, we denote by
$\theta_{ij}(g)_x$ the interior dihedral angle between $F_i$ and $F_j$
at $x$. On the relative interior of $E$, this angle is measured on
the side occupied by $M$ in a normal two-plane to $E$. It extends
continuously to $\partial E$ by transversality.
We call $M$ \emph{infinitesimally convex} if
$\theta_{ij}(g)_x<\pi$ at every point of every codimension-two face.
\end{definition}

We have the following lemma for infinitesimally convex polyhedral manifolds. 

\begin{lemma}\label{lem:local-defining-functions}
Let $M\subset M^\dagger$ be an infinitesimally convex polyhedral
manifold, and fix $p\in\partial M$. Let $F_1,\ldots,F_\ell$ be the
codimension-one faces containing $p$, and let $H_i$ be a smooth
hypersurface containing $F_i$ near $p$. There exist an open
neighborhood $U$ of $p$ in $M^\dagger$, smooth defining functions
$h_i$ for $H_i$ on $U$, and a vector $v\in T_pM^\dagger$ such that
\[
    M\cap U=\bigcap_{i=1}^{\ell}\{x\in U:h_i(x)\geq0\},
    \qquad dh_i(p)[v]>0\quad (1\leq i\leq\ell).
\]
Moreover, $F_i\cap U=M\cap U\cap\{h_i=0\}$ for each $i$.
\end{lemma}

\begin{definition}[Polyhedral map]\label{def:polyhedralMap}
Let $M$ be a polyhedral manifold and let $P\subset\R^m$ be an
$m$-dimensional convex Euclidean polyhedron. A \emph{polyhedral map}
from $M$ to $P$ consists of a continuous map of pairs
\[
    f\colon (M,\partial M)\to(P,\partial P)
\]
and an assignment $F_i\mapsto\Phi(F_i)$ from the codimension-one
faces of $M$ to those of $P$, subject to the following conditions.
\begin{enumerate}
    \item For each codimension-$k$ face $F$ of $M$, $k\geq1$, there
    exists a codimension-$k$ face $G$ of $P$ such that
    \[
        f(F)\subseteq G\subseteq
        \bigcap_{F_i\supseteq F}\Phi(F_i).
    \]
    \item If $F_i$ and $F_j$ share a codimension-two face of $M$,
    then $\Phi(F_i)\cap\Phi(F_j)$ is a codimension-two face of $P$.
\end{enumerate}
\end{definition}

Note that the assignment $F_i\mapsto\Phi(F_i)$ specifies which dihedral angles of the domain and the target 
to compare. 

\begin{lemma}\label{lem:smooth-polyhedral-map}
Every polyhedral map $f\colon M\to P$ is homotopic, through polyhedral
maps with the same face assignment, to a map $\widetilde f$ that extends
to a smooth map from a neighborhood of $M$ in $M^\dagger$ into $\R^m$.
The extension can be chosen constant near each vertex of $M$.
\end{lemma}
\begin{proof}
The boundary faces form a locally finite family of closed subsets of
$M$. Thus each $x\in M$ has an open neighborhood $U_x$ in $M^\dagger$
meeting only faces that contain $x$. On $\bigcup_{x\in M}U_x$, choose
a locally finite smooth partition of unity $\{\psi_a\}$ subordinate to
this cover, with $\operatorname{supp}\psi_a\subset U_{x_a}$, and set
\[
    \widetilde f(y)=\sum_a\psi_a(y)f(x_a).
\]
By convexity, $\widetilde f$ takes values in $P$. Let $F$ be a face
of $M$ and let $G$ be any face of $P$ containing $f(F)$. If $y\in F$
and $\psi_a(y)>0$, then $U_{x_a}$ meets $F$, so $x_a\in F$. Hence
$\widetilde f(y)\in G$ by convexity of $G$. The straight-line homotopy
$(1-t)f+t\widetilde f$ therefore maps $F$ into $G$ for every $t\in[0,1]$
and preserves the given assignment of codimension-one faces.

If $v$ is a vertex, any $U_{x_a}$ containing $v$ meets the face
$\{v\}$, so $x_a=v$. By local finiteness, a neighborhood of $v$
meets only supports containing $v$. On this neighborhood
$\widetilde f\equiv f(v)$.
\end{proof}

\begin{remark}
	Since $P$ is Euclidean, its scalar curvature and the mean curvature of
each facet vanish, and its dihedral angles are constant along the
respective ridges. Thus replacing $f$ by $\widetilde f$ preserves all
the comparisons in our theorems. This may not be true if we consider more general Riemannian polyhedral manifolds as the 
target space, in which case we may need to impose stronger conditions on the types of polyhedral maps.  
\end{remark}

\section{Review of the smoothing}\label{sec:smoothing}

In this section we review the smoothing used in the proofs of Theorems \ref{thm:dihedralRigidity} and \ref{thm:2systole}. We use the codimension-two construction of \cite[Section~2.2.2]{WangXie26} and the smooth approximation of Bi \cite[Section~2]{Bi26}. A key step is to deform the face normals $N_i$ to a common field $N$ while retaining the angle comparison. This construction already appears and plays a key role in the proof of Wang--Xie--Yu \cite[proof of Theorem~6.1, Step~(1)]{Wang:2021tq}. The formulation we use here is from the survey \cite[Lemma~6.2 and Proposition~6.3]{WangXieYu26}. Later, Bi incorporated this deformation into the smoothing process \cite[(2.15)]{Bi26}.

\subsection{Smoothing a polyhedral manifold}

Let $(M^n,g)$ be a compact polyhedral manifold, and $f\colon M\to P$ a polyhedral map to a convex Euclidean polyhedron $P\subset\R^m$. Throughout this subsection, we will not use the scalar curvature and mean curvature comparison conditions in Theorem \ref{thm:dihedralRigidity} and Theorem \ref{thm:2systole}. Recall the dihedral angle comparison
\begin{equation}
	\theta_{ij}(g)\leq f^*\theta_{ij}(g_{eu})\textup{ on each codimension two face }F_{ij}.
\end{equation}
Let $\nu_i$ be the unit outer normal vector field of $F_i$, and $N_i$ the constant unit outer normal vector of the corresponding face of $P$. Since $\langle\nu_i,\nu_j\rangle=-\cos\theta_{ij}(g)$, the comparison is equivalent to infinitesimal convexity together with
\begin{equation}
	\langle\nu_i,\nu_j\rangle\leq \langle N_i,N_j\rangle\textup{ on each codimension two face }F_{ij}.
\end{equation}

More generally, the $N_i$ may simply be smooth unit sections of the trivial $\R^m$-bundle over the respective faces $F_i$. In addition to the above comparison, we assume that there exists a smooth unit vector field $N$ near $\partial M$ with values in $\R^m$ such that
\begin{equation}
	\langle N,N_i\rangle>0\quad\textup{on }F_i.
\end{equation}
When $m=n$, the topological assumption is that the degree of $N\colon \partial M\to\sph^{n-1}$ is non-zero.

For any sufficiently small $\varepsilon>0$, the smoothing process gives a smooth manifold with boundary $(M_\varepsilon,\partial M_\varepsilon,g_\varepsilon)$ and a map $f_\varepsilon\colon \partial M_\varepsilon\to \sph^{m-1}$. The manifold $M_\varepsilon$ is indeed contained inside $M$, and $g_\varepsilon=g|_{M_\varepsilon}$. On most of $\partial M_\varepsilon$, $f_\varepsilon$ coincides with the map $N_i$. The main goal of this subsection is to estimate
\begin{equation}
	(H(g_\varepsilon)-\|df_\varepsilon\|_{\tr})_- .
\end{equation}
Here $\|df_\varepsilon\|_{\tr}$ is the sum of the singular values of $df_\varepsilon$ for the induced metric $g_\varepsilon$. We estimate the coefficient in the trace inequality
\begin{equation}
	\int_{\Delta_\varepsilon}(H(g_\varepsilon)-\|df_\varepsilon\|_{\tr})_-u^2
	\leq T_\varepsilon\|u\|_{H^1(M_\varepsilon)}^2 ,
\end{equation}
where $\Delta_\varepsilon$ consists of the pieces where the boundary or the map is modified, as specified below. Throughout the construction, $C$ denotes a positive constant independent of $\varepsilon$, which may vary from line to line.

 We denote by $\rho$ the distance to the codimension two skeleton $S_2$, and by $r$ the distance to the codimension three skeleton $S_3$, with distance to the empty set taken to be $+\infty$. We set $\Sigma_\varepsilon=\partial M_\varepsilon$ and $\Delta_\varepsilon=\{x\in\Sigma_\varepsilon:\rho(x)\leq\varepsilon\text{ or }r(x)\leq\sqrt\varepsilon\}$.
 
 \medskip

\noindent \underline{0. Interior of $M$}

 \medskip

For interior points that are $\varepsilon$ away from $\partial M$, we have $M_\varepsilon=M$ locally.

Let $h_i$ be the defining functions in Lemma \ref{lem:local-defining-functions}, patched by a partition of unity and positive on $M\setminus F_i$. Let $u_\varepsilon$ be the minimum of the $h_i$ regularized by convolving $\min(x_1,\ldots,x_\ell)$ with a smooth even mollifier of radius $c\varepsilon$, and set $M_\varepsilon=M\cap\{u_\varepsilon\geq0\}$. By the common strictly inward direction and concavity, $|du_\varepsilon|$ is bounded away from zero on $\Sigma_\varepsilon$ and $\second_{\partial M_\varepsilon}\geq-Cg$. Along a smooth strictly inward flow, the two boundaries are uniformly Lipschitz graphs a distance $O(\varepsilon)$ apart. Linear rescaling along the flow in a fixed collar gives a uniform bi-Lipschitz equivalence. Reflection gives uniform $H^1$ extensions, and integration along the flow gives, for any $\eta>0$,
\begin{equation}\label{eq:uniform-trace}
	\int_{\Sigma_\varepsilon}u^2\leq\eta\int_{M_\varepsilon}|\nabla u|^2+C_\eta\int_{M_\varepsilon}u^2.
\end{equation}

 \medskip
 
\noindent\underline{1. Interior of codimension one faces}

 \medskip

For points in the interior of codimension one faces $F_i$, $\varepsilon$ away from codimension two faces, we have $M_\varepsilon=M$ and $f_\varepsilon$ equals $N_i$ if $r\geq\sqrt\varepsilon$.

Indeed, only faces within $Cc\varepsilon$ contribute. Projecting to $\{h_i=0\}$ and moving strictly inward there for $F_i$ gives $\dist(x,F_i)\leq Ch_i(x)$, since the neighboring defining functions start at least at $-Ch_i(x)$ and increase at a uniform positive rate. Short paths in the Lipschitz graphs $\partial M$ and $\partial F_i$ cross the boundaries of the respective faces. Thus $\rho\leq Cc\varepsilon$ if two faces contribute and $r\leq Cc\varepsilon$ if three do. We take $c$ sufficiently small.

 \medskip

\noindent\underline{2. Near the interior of codimension two faces}

 We pick $L=\varepsilon^{-1/2}$, where $L>0$ is very large and $L\ll\varepsilon^{-1}$. We consider the region where $r>L\varepsilon$. Near a codimension two face $F_{ij}$ when $\rho<\varepsilon$, the smoothing is constructed by a smooth face connecting $F_i$ to $F_j$, and correspondingly $N_i$ to $N_j$ with angular velocity proportional to that of the rotation from $\nu_i$ to $\nu_j$.
 
We use the construction of Wang and Xie \cite[Section~2.2.2, equations (2.8)--(2.11)]{WangXie26}. In the two transverse coordinates $h_i,h_j$, the regularized minimum rounds the corner by a smooth convex curve that agrees with the two faces. The curved part has length at most
$C\varepsilon$. The outward normal of the curve rotates from $\nu_i$ to $\nu_j$ with angular velocity $v$. Note that here the dominant term of the mean curvature is $v$. More precisely, let $s$ be the fraction of the shorter arc from $-\nabla h_i/|\nabla h_i|$ to $-\nabla h_j/|\nabla h_j|$ traversed by the outward normal. Then $v=\arccos\langle\nu_i,\nu_j\rangle\,|\nabla_{\Sigma_\varepsilon}s|\leq C/\varepsilon$, with the angle evaluated on $F_{ij}$. Indeed, the weight of $dh_i$ in $du_\varepsilon$ decreases from one to zero as $\xi=h_i-h_j$ increases. Differentiating this weight gives a nonnegative term of rank at most one in the second fundamental form, with trace $v+O(1)$. The remaining terms are bounded.

Now along this curve, we rotate from $N_i$ to $N_j$ with the same parameter $s$ and angular velocity
$$V=v\cdot\frac{\arccos\langle N_i,N_j\rangle}{\arccos\langle \nu_i,\nu_j\rangle}.$$
By the inner product comparison condition, we have $V\leq v$. Note that here the dominant term of $\|df_\varepsilon\|_\tr$ is exactly $V$, since differentiating the smooth extensions of the $N_i$ contributes only $O(1)$. Therefore, passing to the metric $g$, we have
$$(H(g_\varepsilon)-\|df_\varepsilon\|_\tr)_-\leq C.$$
By the trace estimate in the next subsection and $\varepsilon|\log\varepsilon|\leq C\sqrt\varepsilon$, the trace coefficient here is at most $C\sqrt{\varepsilon}$.
  
  \medskip
  
 \noindent\underline{3.1. Passing from codimension two faces to codimension three faces}

  \medskip
 
We recall the spherical contraction of Wang, Xie and Yu \cite[Lemma~6.2]{WangXieYu26}. On each original face it gives the path from $N_i$ to $N$.
\begin{lemma}\label{lemma:sphericalPath}
	Let $N$ be the north pole of the unit sphere. To each $v$ in the open upper hemisphere one may assign a smooth path $v_t$ from $v$ to $N$, $0\leq t\leq1$, such that $\langle u_t,v_t\rangle$ is nondecreasing in $t$ for every pair $u,v$ in that hemisphere.
\end{lemma}
\begin{proof}
	For $\sph^0$ the path is constant. Otherwise write $v=\cos a\,N+\sin a\,V$, where $0\leq a<\pi/2$ and $V$ is a unit vector perpendicular to $N$. Set
	\[
	v_t=\cos((1-t)a)N+\sin((1-t)a)V .
	\]
	This formula is smooth at $v=N$, as is seen from $v_t=\exp_N((1-t)\exp_N^{-1}v)$. If $u=\cos b\,N+\sin b\,U$ and $q=1-t$, then
	\[
	\langle u_t,v_t\rangle
	=\cos(q(a-b))-(1-\langle U,V\rangle)\sin(qa)\sin(qb).
	\]
	The right-hand side is nonincreasing in $q\in[0,1]$, since $a,b<\pi/2$. Thus spherical distance is nonincreasing under this contraction.
\end{proof}
 
For $\varepsilon<r<L\varepsilon$, we fix the geometry of $M_\varepsilon$ and use the path in Lemma \ref{lemma:sphericalPath} to connect the already constructed map to $N$. By the lemma, the contraction with $N$ fixed does not increase $\|df_\varepsilon\|_\tr$. Varying $N$ contributes at most a constant $C$.

Therefore, the only remaining contribution is the derivative of the path parameter. We choose it to be one for $r\leq\varepsilon$ and zero for $r\geq L\varepsilon$, with derivative bounded by $\frac{C}{r\log L}$. Indeed,
$$\frac{1}{\log L}\Big(\log r\Big)_\varepsilon^{L\varepsilon}=1.$$
We may smooth $r$ at scale $\varepsilon/4$ and use a smooth cutoff in this logarithmic variable, constant near both endpoints. On this part, we have
$$(H(g_\varepsilon)-\|df_\varepsilon\|_{\tr})_-\leq \frac{C}{r\log L}+C.$$

By Lemma \ref{lemma:trace-estimate-3.2}, recalling that $L=\varepsilon^{-1/2}$, we have
\begin{equation}
	\int_{\varepsilon<r<L\varepsilon}(H(g_\varepsilon)-\|df_\varepsilon\|_{\tr})_- u^2\leq \frac{C}{\sqrt{|\log\varepsilon|}}\|u\|_{H^1(M_\varepsilon)}^2.
\end{equation}

\medskip

 \noindent\underline{3.2. Near codimension three skeleton}

 \medskip
 
Finally, when $r<\varepsilon$, we smooth the entire codimension three skeleton, and define $f_\varepsilon=N$. In this case, $\second_{\partial M_\varepsilon}\geq-Cg$ and $dN$ is bounded. So we have
\begin{equation}
	(H(g_\varepsilon)-\|df_\varepsilon\|_\tr)_-\leq C
\end{equation}
for some constant $C>0$. Hence by the trace estimate below applied to $1_{\{r<\varepsilon\}}$, here the trace coefficient contribution is at most $C\varepsilon$.

 \medskip
 
We now give the trace inequality estimate used in Step 3.1.
\begin{lemma}\label{lemma:trace-estimate-3.2}
	Let $(M,g)$ be as above. Let $r$ be the distance function to the codimension three skeleton. Consider the function
	$$h_{\varepsilon,L}\coloneqq 1_{\varepsilon<r<L\varepsilon}\cdot \frac{1}{r\log L}.$$
	Then
	$$\int_{\partial M_\varepsilon} h_{\varepsilon,L} u^2\leq \frac{C}{\sqrt{\log L}}\|u\|^2_{H^1(M_\varepsilon)}.$$
\end{lemma}
\begin{proof}
	It suffices to consider the model $\R^3_+=\R^2\times[0,+\infty)$, where $r$ is the distance to the origin and $h_{\varepsilon,L}$ is supported on $\R^2\times\{0\}$. The three-dimensional Sobolev trace inequality is
	\begin{equation}
		\|u\|_{L^4(\R^2)}^2\leq C\|u\|_{H^1(\R^3_+)}^2.
	\end{equation}
	By construction
	\begin{equation}
		\|h_{\varepsilon,L}\|_{L^2(\R^2)}^2=\int_\varepsilon^{L\varepsilon}\int_0^{2\pi} \frac{1}{r^2(\log L)^2}r\,d\phi\,dr=\frac{2\pi}{\log L}.
	\end{equation}
	Thus by the Cauchy--Schwarz inequality,
	\begin{equation}
		\int_{\R^2} h_{\varepsilon,L}u^2\leq \|h_{\varepsilon,L}\|_{L^2(\R^2)}\|u^2\|_{L^2(\R^2)}\leq \frac{C}{\sqrt{\log L}}\|u\|_{H^1(\R^3_+)}^2.
	\end{equation}
	In the uniform graph charts, project each codimension three face to the base and flatten its smooth extension there. In the two transverse variables $z$ the weight is bounded by $C1_{\{|z|\leq CL\varepsilon\}}/(\max\{\varepsilon,|z|\}\log L)$, with the same $L^2$ bound. Apply the model estimate on each slice and integrate in the remaining variables.
\end{proof}

To summarize, we obtain the following.
\begin{proposition}\label{prop:smoothing}
	Let $(M,g)$ be a compact infinitesimally convex polyhedral manifold, and let $N_i\colon F_i\to\sph^{m-1}$ be a smooth map on each codimension one face $F_i$. Assume that
	\begin{equation*}
		\langle\nu_i,\nu_j\rangle\leq \langle N_i,N_j\rangle\textup{ on each codimension two face }F_{ij},
	\end{equation*}
	where $\nu_i$ is the unit outer normal vector field of $F_i$. Assume that there exists a smooth map $N$ defined near $\partial M$ with values in $\sph^{m-1}$ such that
	\begin{equation*}
		\langle N,N_i\rangle>0\quad\textup{on }F_i.
	\end{equation*}
	Then for any sufficiently small $\varepsilon>0$, there exists a submanifold $(M_\varepsilon,g_\varepsilon)$ with $g_\varepsilon=g|_{M_\varepsilon}$ and the following properties.
	\begin{enumerate}
		\item $M_\varepsilon\subset M$, and $M_\varepsilon$ is a compact manifold with smooth boundary.
		\item $(M_\varepsilon,g_\varepsilon)$ is uniformly bi-Lipschitz equivalent to $(M,g)$, and the inclusion is a homotopy equivalence.
		\item $M_\varepsilon=M$ for points that are $\varepsilon$-away from the codimension two skeleton of $M$.
		\item There exists a smooth map $f_\varepsilon\colon \partial M_\varepsilon\to \sph^{m-1}$ homotopic to $N|_{\partial M_\varepsilon}$ such that $f_\varepsilon=N_i$ on each face $F_i$ at points $\sqrt{\varepsilon}$-away from codimension two faces, and
			\begin{equation*}
			\int_{\Delta_\varepsilon}(H(g_\varepsilon)-\|df_\varepsilon\|_\tr)_-u^2\leq \frac{C}{\sqrt{|\log\varepsilon|}} \|u\|^2_{H^1(M_\varepsilon)}
		\end{equation*}
		for any $u\in H^1(M_\varepsilon)$, where $\Delta_\varepsilon$ consists of the points of $\partial M_\varepsilon$ within $\varepsilon$ of the codimension two skeleton or $\sqrt\varepsilon$ of the codimension three skeleton.
	\end{enumerate}
\end{proposition}
Indeed, $\langle f_\varepsilon,N\rangle>0$ throughout the construction, so the normalized straight-line homotopy suffices.

\subsection{Smoothing with an angle defect}
In this subsection, we consider a slightly more general situation where a defect is allowed in the inner product comparison. Suppose that the $N_i(t)$ depend smoothly on $t$, with $N_i(0)=N_i$, and
\begin{equation}
	\langle\nu_i,\nu_j\rangle\leq \langle N_i(t),N_j(t)\rangle+C|t|\textup{ on each codimension two face }F_{ij}
\end{equation}
for $|t|$ sufficiently small. We apply the same smoothing process with $N_i$ replaced by $N_i(t)$.
\begin{itemize}
	\item In the interior of codimension one faces $F_i$ away from $\Delta_\varepsilon$, $f_{\varepsilon,t}$ is still equal to $N_i(t)$.
	\item Near a codimension two face $F_{ij}$, where $\rho\leq\varepsilon$ and $r\geq L\varepsilon$, the angular velocity $V$ may exceed $v$ by at most $C|t|/\varepsilon$. This produces an error
	$$(H(g_\varepsilon)-\|df_{\varepsilon,t}\|_{\tr})_-\leq C(1+\frac{|t|}{\varepsilon}).$$
	\item Near codimension three or higher faces, we denote by $r$ the distance to the singularity. 
	\begin{itemize}
		\item For $\varepsilon<r<L\varepsilon$, we use the path in Lemma \ref{lemma:sphericalPath} as before. Thus we have
		$$(H(g_\varepsilon)-\|df_{\varepsilon,t}\|_{\tr})_-\leq \frac{C}{r\log L}+C+\frac{C|t|}{\varepsilon}1_{\{\rho\leq\varepsilon\}}.$$
		\item For $r<\varepsilon$, we still set $f_{\varepsilon,t}=N$.
	\end{itemize} 
\end{itemize}

 \medskip
 
We estimate the extra trace contribution above.
\begin{lemma}\label{lem:ridge-trace}
	Let $(M,g)$ be as above. Let $\rho$ be the distance function to the codimension two skeleton. Consider the function
	$$h_\varepsilon\coloneqq 1_{\rho\leq\varepsilon}\cdot \frac{1}{\varepsilon}.$$
	Then
	$$\int_{\partial M_\varepsilon} h_\varepsilon u^2\leq C|\log\varepsilon|\cdot \|u\|^2_{H^1(M_\varepsilon)}.$$
\end{lemma}
\begin{proof}
	Slicing as in Lemma \ref{lemma:trace-estimate-3.2}, it suffices to consider the model $M=\R^2_+=\R\times[0,+\infty)$, where $\partial M=\R$ and $\rho=|x|$. The half-space trace inequality is
	\begin{equation}
		\|u\|_{H^{1/2}(\R)}\leq C\|u\|_{H^1(\R^2_+)},
	\end{equation}
	where
	\begin{equation}
		\|u\|_{H^{1/2}(\R)}^2=\int_\R\sqrt{1+\xi^2}|\widehat u(\xi)|^2d\xi.
	\end{equation}
	
	We decompose $u=u_{\mathrm{low}}+u_{\mathrm{high}}$, where
	\begin{equation}
		\widehat{u_{\mathrm{low}}}=1_{|\xi|\leq\varepsilon^{-1}}\cdot \widehat u,\textup{ and }
		\widehat{u_{\mathrm{high}}}=1_{|\xi|>\varepsilon^{-1}}\cdot \widehat u.
	\end{equation}
	By the Fourier inverse transform formula and the Cauchy--Schwarz inequality,
	\begin{equation}
\begin{split}
			|u_{\mathrm{low}}(x)|^2\leq&\Big(\int_{|\xi|\leq\varepsilon^{-1}}|\widehat u(\xi)|d\xi\Big)^2\leq \int_{|\xi|\leq\varepsilon^{-1}}\frac{1}{\sqrt{1+\xi^2}}d\xi\int_\R\sqrt{1+\xi^2}|\widehat u(\xi)|^2d\xi\\
			\leq&C|\log\varepsilon|~\|u\|_{H^{1/2}(\R)}^2.
\end{split}
	\end{equation}
	By the Plancherel inequality,
	\begin{equation}
		\|u_{\mathrm{high}}\|^2_{L^2(\R)}\leq C\int_{|\xi|>\varepsilon^{-1}}|\widehat u(\xi)|^2d\xi\leq C\varepsilon\int_\R\sqrt{1+\xi^2}|\widehat u(\xi)|^2d\xi=C\varepsilon\|u\|_{H^{1/2}(\R)}^2.
	\end{equation}
	Therefore,
	\begin{equation}
		\frac{1}{\varepsilon}\int_{|x|\leq\varepsilon}u^2dx\leq \frac{2}{\varepsilon}\int_{|x|\leq\varepsilon}u_{\mathrm{low}}^2dx+\frac{2}{\varepsilon}\|u_{\mathrm{high}}\|_{L^2(\R)}^2\leq C|\log\varepsilon|~\|u\|_{H^{1/2}(\R)}^2.
	\end{equation}
	This finishes the proof.
\end{proof}
Therefore, for $|t|$ sufficiently small, the extra contribution is at most
\begin{equation}
	\frac{C|t|}{\varepsilon}\int_{\{\rho\leq\varepsilon\}\cap\Sigma_\varepsilon} u^2\leq C|t\log\varepsilon|\|u\|_{H^1(M_\varepsilon)}^2.
\end{equation}

We summarize this slightly more general situation as follows.
\begin{proposition}\label{prop:smoothing-t-error}
	Let $(M,g)$ be a compact infinitesimally convex polyhedral manifold, and let $N_i(t)\colon F_i\to\sph^{m-1}$ be a smooth family of maps on each codimension one face $F_i$. Assume that
	\begin{equation*}
	\langle\nu_i,\nu_j\rangle\leq \langle N_i(t),N_j(t)\rangle+C|t|\textup{ on each codimension two face }F_{ij},
	\end{equation*}
	where $\nu_i$ is the unit outer normal vector field of $F_i$. Assume that there exists a smooth map $N$ defined near $\partial M$ with values in $\sph^{m-1}$ such that
	\begin{equation*}
		\langle N,N_i(t)\rangle>0\quad\textup{on }F_i.
	\end{equation*}
	Then for any sufficiently small $\varepsilon>0$ and $|t|$, there exists a submanifold $(M_\varepsilon,g_\varepsilon)$ with $g_\varepsilon=g|_{M_\varepsilon}$ and the following properties.
	\begin{enumerate}
		\item $M_\varepsilon\subset M$, and $M_\varepsilon$ is a compact manifold with smooth boundary.
		\item $(M_\varepsilon,g_\varepsilon)$ is uniformly bi-Lipschitz equivalent to $(M,g)$, and the inclusion is a homotopy equivalence.
		\item $M_\varepsilon=M$ for points that are $\varepsilon$-away from the codimension two skeleton of $M$.
		\item There exists a smooth map $f_{\varepsilon,t}\colon \partial M_\varepsilon\to \sph^{m-1}$ homotopic to $N|_{\partial M_\varepsilon}$ such that $f_{\varepsilon,t}=N_i(t)$ on each face $F_i$ at points $\sqrt{\varepsilon}$-away from codimension two faces, and
	\begin{equation*}
	\int_{\Delta_\varepsilon}(H(g_\varepsilon)-\|df_{\varepsilon,t}\|_\tr)_-u^2\leq C\Big(\frac{1}{\sqrt{|\log\varepsilon|}}+|t\log\varepsilon|\Big)\cdot  \|u\|^2_{H^1(M_\varepsilon)}
\end{equation*}
		for any $u\in H^1(M_\varepsilon)$, where $\Delta_\varepsilon$ consists of the points of $\partial M_\varepsilon$ within $\varepsilon$ of the codimension two skeleton or $\sqrt\varepsilon$ of the codimension three skeleton.
	\end{enumerate}
\end{proposition}

\section{Dihedral rigidity}\label{sec:dihedral}
In this section, we prove dihedral rigidity, Theorem \ref{thm:dihedralRigidity}, using the minimal surface method. We assume $n\geq2$.
We emphasize that there is no spin assumption for $M$ or the map $f$. For simplicity of notation, from now on, we denote by $\theta_{ij}=\theta_{ij}(g)$ the dihedral angles of $(M,g)$, and by $\overbar\theta_{ij}=f^*\theta_{ij}(g_{eu})$ the dihedral angles of $(P,g_{eu})$.

The proof strategy is as follows. 
\begin{enumerate}
	\item First, we prove a spectral version of Theorem \ref{thm:dihedralRigidity}. More precisely, we define an energy functional on $(M,g)$ and prove that the bottom energy is equal to zero under the assumptions of the theorem. This directly implies that under the assumptions of Theorem \ref{thm:dihedralRigidity}, the scalar curvature and mean curvature vanish. 
	\item Next, we deduce the rigidity by variation of the metric and the map. Conceptually, we propose geometric conditions including Ricci-flatness, the boundary faces being totally geodesic, and a codimension-two identity. If any condition fails, then the corresponding variation contradicts the spectral version. This proves the proposed geometric conditions, which are adequate to deduce the rigidity.
\end{enumerate} 

\subsection{Spectral extremality}
In this subsection, we begin by proving a spectral version of Theorem \ref{thm:dihedralRigidity}. This directly implies the scalar curvature and mean curvature extremality part of Theorem \ref{thm:dihedralRigidity}.

Let $(M^n,g)$ be a compact connected infinitesimally convex polyhedral manifold. We define the energy functional for $n\geq 3$
\begin{equation}\label{eq:energy}
	Q_{g}(u)=\frac{4(n-1)}{n-2}\int_{M} |\nabla u|^2 d\mathcal H^n_{g}+\int_{M} \Sc(g)u^2 d\mathcal H^n_{g}+\sum_i2\int_{F_i}H_g(F_i)u^2d\mathcal H^{n-1}_{g}.
\end{equation}
Denote by $\lambda_g$ its bottom energy
\begin{equation}\label{eq:bottomQ}
	\lambda_g=\inf_{u\in H^1(M),u\ne0}\frac{Q_g(u)}{\|u\|^2_{L^2(M)}}.
\end{equation}
For $n=2$, we replace the coefficient $\frac{4(n-1)}{n-2}$ of the Dirichlet integral by $2$ throughout. We denote this coefficient by $A$ and write $H_g(F_i)$ and $\second_i$ for the mean curvature and the second fundamental form of $F_i$, respectively.

The goal of this subsection is to prove the following.

\begin{proposition}\label{prop:spectralDihedral}
		Let $(M^n,g)$ be a compact connected polyhedral manifold and $f\colon M\to P$ a polyhedral map of non-zero degree to a Euclidean convex polyhedron. Assume that 
	$$\theta_{ij}(g)\leq\overbar \theta_{ij}.$$
	Then $\lambda_g\leq 0$.
\end{proposition}

\begin{proof}
	Assume to the contrary that $\lambda_g>0$.
	We use the smooth representative of $f$ in Lemma \ref{lem:smooth-polyhedral-map}. The map $N_i\colon F_i\to\sph^{n-1}$ is defined as the pull-back of the constant unit outer normal vector field of the corresponding face of $P$. In particular, $dN_i=0$. The map $N$ is defined as the pull-back of a smooth vector field defined near $\partial P$ that points outward. For example, we can take
	\begin{equation}
		N(x)=\frac{f(x)-p_0}{|f(x)-p_0|},~x\textup{ near }\partial M,
	\end{equation}
	where $p_0\in P$ is any interior point.
	 Therefore the conditions of Proposition \ref{prop:smoothing} are verified. 
	 
	Let $(M_\varepsilon,g_\varepsilon)$ and $f_\varepsilon\colon \partial M_\varepsilon\to\sph^{n-1}$ be as in Proposition \ref{prop:smoothing}, where $g_\varepsilon=g|_{M_\varepsilon}$. By radial projection, $\deg f_\varepsilon=\deg(N|_{\partial M})=\deg f$.  
	We consider the energy functional for $(M_\varepsilon,g_\varepsilon)$:
	\begin{equation}
		\begin{split}
			Q_{g_\varepsilon}(v)=&A\int_{M_\varepsilon} |\nabla v|^2 d\mathcal H^n_{g_\varepsilon}+\int_{M_\varepsilon} \Sc(g_\varepsilon)v^2 d\mathcal H^n_{g_\varepsilon}\\
			&+2\int_{\partial M_\varepsilon} (H(g_\varepsilon)-\|df_\varepsilon\|_\tr)v^2d\mathcal H^{n-1}_{g_\varepsilon}.
		\end{split}
	\end{equation}
	Define $\lambda_{g_\varepsilon}$ as the minimal energy:
	\begin{equation}
		\lambda_{g_\varepsilon}\coloneqq \inf_{v\in H^1(M_\varepsilon),v\ne0}\frac{Q_{g_\varepsilon}(v)}{\|v\|^2_{L^2(M_\varepsilon)}}.
	\end{equation}
	When $f_\varepsilon$ is replaced by a map $F$, we also write $\lambda_{\varepsilon,F}$ for the corresponding bottom energy.
	
	Note that
	\begin{equation}\label{eq:QepsilonDecomp}
		\begin{split}
			Q_{g_\varepsilon}(v)=&A\int_{M_\varepsilon} |\nabla v|^2+\int_{M_\varepsilon} \Sc(g_\varepsilon)v^2
			+2\int_{\partial M_\varepsilon\setminus \Delta_\varepsilon} H(g)v^2\\
			&+2\int_{\Delta_\varepsilon} (H(g_\varepsilon)-\|df_\varepsilon\|_\tr)v^2,
		\end{split}
	\end{equation}
	where off $\Delta_\varepsilon$, $\partial M_\varepsilon$ coincides with $\partial M$ and $f_\varepsilon=N_i$ with $df_\varepsilon=0$ on each $F_i$.
	
	By the uniform trace inequality \eqref{eq:uniform-trace}, the first line of \eqref{eq:QepsilonDecomp} is bounded below by
	\begin{equation*}
		\frac{3A}{4}\int_{M_\varepsilon} |\nabla v|^2-C\int_{M_\varepsilon}v^2.
	\end{equation*}
	
	By Proposition \ref{prop:smoothing}, the second line of \eqref{eq:QepsilonDecomp} satisfies
	\begin{align*}
		&2\int_{\Delta_\varepsilon} (H(g_\varepsilon)-\|df_\varepsilon\|_\tr)v^2d\mathcal H^{n-1}_{g_\varepsilon}\\
		\geq&~ -2\int_{\Delta_\varepsilon} (H(g_\varepsilon)-\|df_\varepsilon\|_\tr)_-v^2d\mathcal H^{n-1}_{g_\varepsilon}\geq~ -\frac{2C}{\sqrt{|\log\varepsilon|}}\|v\|_{H^1(M_\varepsilon)}^2.
	\end{align*}
	Therefore, we obtain
	\begin{equation}\label{eq:uniform-energy}
		Q_{g_\varepsilon}(v)\geq \frac A2\int_{M_\varepsilon}|\nabla v|^2-C\int_{M_\varepsilon}v^2
	\end{equation}
	for $\varepsilon$ sufficiently small. It follows that
	\begin{equation}\label{eq:liminf-spectral}
		\liminf_{\varepsilon\to0}\lambda_{g_\varepsilon}\geq\lambda_g.
	\end{equation}
	Indeed, normalized first eigenfunctions are bounded in $H^1$ by \eqref{eq:uniform-energy} and testing with a fixed interior function. Their extensions subconverge weakly in $H^1(M)$ and strongly in $L^2(M)$ and $L^2(\partial M)$. The limit has norm one in $L^2(M)$, so the assertion follows by lower semicontinuity on interior compact sets and strong trace convergence. This holds for any $A>0$.
	When $\varepsilon$ is sufficiently small, we see that $\lambda_{g_\varepsilon}>0$.

	If $\lambda_{g_\varepsilon}>0$, then by the trace inequality we can choose a smooth function $h>\|df_\varepsilon\|_\tr$ sufficiently close to $\|df_\varepsilon\|_\tr$ in the uniform norm so that the following eigenvalue problem has positive first eigenvalue $\lambda$:
	\begin{equation}
		\begin{cases}
			\displaystyle-A\Delta v+\Sc(g_\varepsilon) v=\lambda v,\\
			\displaystyle\frac{\partial v}{\partial \nu}=-\frac2A\big(H(g_\varepsilon)-h\big)v,
		\end{cases}
	\end{equation}
	where $\nu$ denotes the unit outer normal vector field of $\partial M_\varepsilon$. Let $v>0$ be a corresponding first eigenfunction.
	
	For $n\geq3$, consider the conformal metric and the non-zero degree map
	$$\hat M\coloneqq M_\varepsilon,~\hat g\coloneqq v^{\frac{4}{n-2}}g_\varepsilon,~\hat f=f_\varepsilon\colon (\partial\hat M,\hat g)\to \sph^{n-1}.$$
	Its scalar curvature is given by
	\begin{equation*}
		\Sc(\hat g)= v^{-\frac{n+2}{n-2}}\Big(-\frac{4(n-1)}{n-2}\Delta v+\Sc(g_\varepsilon)v\Big)=\lambda v^{-\frac{4}{n-2}}>0,
	\end{equation*}
	and its mean curvature is given by
	\begin{equation*}
		H(\hat g)=v^{-\frac{2}{n-2}}\Big(H(g_\varepsilon)+\frac{2(n-1)}{n-2}\frac 1 v \frac{\partial v}{\partial \nu}\Big)=v^{-\frac{2}{n-2}}h>\|d\hat f\|_{\tr,\hat g|_{\partial\hat M}}.
	\end{equation*}
	This leads to a contradiction with \cite[Theorem 2.1]{WWXZ26}. For $n=2$, take $\hat g=v^2g_\varepsilon$. Then $\Sc(\hat g)=v^{-2}(\lambda+2|\nabla\log v|^2)>0$ and $H(\hat g)=v^{-1}h>\|df_\varepsilon\|_{\tr,\hat g}$. Since $\int_{\partial M_\varepsilon}\|df_\varepsilon\|_{\tr,\hat g}\,d\mathcal H^1_{\hat g}\geq 2\pi|\deg f_\varepsilon|$ and $\chi(M_\varepsilon)\leq 1$, this contradicts Gauss--Bonnet. The same argument gives $\lambda_{\varepsilon,F}\leq 0$ for any smooth boundary map $F$ of non-zero degree. This finishes the proof.
\end{proof}

\begin{corollary}\label{corollary:sc-mean-extremality}
	Let $(M^n,g)$ be a compact connected polyhedral manifold and $f\colon M\to P$ a polyhedral map with non-zero degree. Assume that 
	$$\Sc(g)\geq 0,~H(g)\geq 0,\textup{ and }\theta_{ij}(g)\leq\overbar \theta_{ij}.$$
	Then $\Sc(g)\equiv 0$ and $H(g)\equiv  0$.
\end{corollary}
\begin{proof}
	If $\Sc(g)>0$ at some point or $H(g)>0$ at some point of a face, then $\lambda_g>0$ by the Poincar\'e and trace inequalities on $(M,g)$. This leads to a contradiction by Proposition \ref{prop:spectralDihedral}.
\end{proof}

\subsection{Variation of the metric}
In this subsection, we apply a variation of the metric to obtain the extremality of Ricci curvature, second fundamental form and dihedral angles.

We first compute the variation of the bottom energy in \eqref{eq:bottomQ}.
\begin{lemma}\label{lemma:variation1}
	Let $(M^n,g)$ be a compact connected infinitesimally convex polyhedral manifold. Assume that $\Sc(g)$ is constant and $H(g)=0$. Let $k$ be a smooth symmetric $2$-tensor field over $M$, and $g_t=g+tk$. Then for any $A>0$, at $t=0$ we have
	\begin{equation}\label{eq:metric-variation}
	\begin{aligned}
		\operatorname{vol}_g(M)\frac{d\lambda_{g_t}}{dt}=&~
	-\int_M\langle \operatorname{Ric}_g,k\rangle d\mathcal H^{n}_g-\sum_{i}\int_{F_i}\langle \second_i,k^{F_i}\rangle d\mathcal H^{n-1}_g\\
	&-\sum_{i<j}\int_{F_{ij}}\frac{(k(\nu_i,\nu_i)+k(\nu_j,\nu_j))\cos\theta_{ij}(g)+2k(\nu_i,\nu_j)}{\sin\theta_{ij}(g)}d\mathcal H^{n-2}_g,
	\end{aligned}
	\end{equation}
	where $k^{F_i}=k|_{TF_i}$ and the sum counts each codimension two face once.
\end{lemma}
\begin{proof}
	Clearly, if $\Sc(g)$ is constant and $H(g)=0$, then the infimum in \eqref{eq:bottomQ} is attained at the normalized constant function $u_0=\operatorname{vol}_g(M)^{-1/2}$. Let $u_t$ be the normalized bottom eigenfunction of $Q_{g_t}$. Since the eigenvalue at $t=0$ is simple and the shifted form is coercive on functions of mean zero, the implicit function theorem applied to the weak eigenvalue equation and normalization gives a differentiable eigenpair. Then
	$$\lambda_{g_t}=A\int_M |\nabla u_t|_{g_t}^2 d\mathcal H^n_{g_t}+\int_M \Sc(g_t)u_t^2 d\mathcal H^n_{g_t}
	+2\sum_{i}\int_{F_i} H_{g_t}(F_i)u_t^2d\mathcal H^{n-1}_{g_t}.$$
	Differentiating with respect to $t$, evaluating at $t=0$, and using the normalization, the constancy of $\Sc(g)$ and $H(g)=0$, we obtain
	\begin{equation}
		\operatorname{vol}_g(M)\frac{d\lambda_{g_t}}{dt}=
	\int_M\frac{d}{dt}\Sc(g_t) d\mathcal H^{n}_g+2\sum_{i}\int_{F_i}\frac{d}{dt}H_{g_t}(F_i) d\mathcal H^{n-1}_g
	\end{equation}
	at $t=0$. Write for short
	\begin{equation}
		W=(\operatorname{div}_g k-d\tr_g(k))^\sharp.
	\end{equation}
	The standard variation formula gives
	$$\frac{d}{dt}\Sc(g_t)=-\langle\operatorname{Ric}_g,k\rangle+\operatorname{div}_g W$$
	and
	$$2\frac{d}{dt}H_{g_t}(F_i)=-\langle W,\nu_i\rangle-\operatorname{div}_{F_i}X_i-\langle \second_i,k^{F_i}\rangle,$$
	where $\nu_i$ is the unit outer normal vector of $F_i$ with respect to $g$, and $X_i$ is the boundary tangential vector field defined uniquely by $\langle X_i,V\rangle=k(\nu_i,V)$ for any $V\in TF_i$.
	
	Though the boundary of $M$ is only piecewise smooth, the divergence theorem on $M$ still holds:
	\begin{equation}
		\int_M \operatorname{div}_g W d\mathcal H^n_{g}=\sum_{i}\int_{F_i}\langle W,\nu_i\rangle d\mathcal H^{n-1}_g.
	\end{equation}
	Therefore,
	\begin{equation}
	\begin{split}
			\operatorname{vol}_g(M)\frac{d\lambda_{g_t}}{dt}=&~
		-\int_M\langle \operatorname{Ric}_g,k\rangle d\mathcal H^{n}_g-\sum_{i}\int_{F_i}\langle \second_i,k^{F_i}\rangle d\mathcal H^{n-1}_g\\
		&-\sum_i\int_{F_i}\operatorname{div}_{F_i} X_i d\mathcal H^{n-1}_g.
	\end{split}
	\end{equation}
	Note that each $F_i$ is again a polyhedral manifold with boundary faces $F_{ij}$. By the divergence theorem, we have
	\begin{equation}
		-\int_{F_i}\operatorname{div}_{F_i} X_i d\mathcal H^{n-1}_g=-\sum_j\int_{F_{ij}}\langle X_i,\nu_{i,j}\rangle d\mathcal H^{n-2}_g,
	\end{equation}
	where $\nu_{i,j}$ is the unit outer normal vector of $F_{ij}$ inside $F_i$. By definition, 
	$$\langle X_i,\nu_{i,j}\rangle=k(\nu_i,\nu_{i,j}).$$
	Note that
	$$\nu_{i,j}=\frac{\cos\theta_{ij}(g)~\nu_i+\nu_j}{\sin\theta_{ij}(g)}.$$
	This finishes the proof.
\end{proof}

\begin{lemma}\label{lemma:RicIITheta}
	Let $(M^n,g)$ be a compact connected polyhedral manifold and let $f\colon M\to P$ be a polyhedral map to a Euclidean convex polyhedron with non-zero degree. Assume that 
	$$\Sc(g)\geq 0,~H(g)\geq 0,\textup{ and }\theta_{ij}(g)\leq\overbar \theta_{ij}.$$
	Then $\operatorname{Ric}_g=0$, $\second_i=0$ for every face $F_i$, and $\theta_{ij}(g)=\overbar \theta_{ij}$ for any codimension two face.
\end{lemma}

\begin{proof}
	By Corollary \ref{corollary:sc-mean-extremality}, we obtain that $\Sc(g)=0$ and $H(g)=0$. Hence $\lambda_g=0$.
	If $\operatorname{Ric}_g\ne 0$, then we choose $k$ in Lemma \ref{lemma:variation1} that is supported in the interior of $M$ and equal to $-\zeta\operatorname{Ric}_g$, where $\zeta\geq0$ is positive at a point where $\operatorname{Ric}_g\ne0$. Thus $\lambda_{g+tk}$ is positive for small $t>0$. This contradicts Proposition \ref{prop:spectralDihedral}.
	
	 Now that $\operatorname{Ric}_g=0$, if $\second_i\ne 0$ on some face $F_i$, then we choose $k$ in Lemma \ref{lemma:variation1} supported near the interior of $F_i$ with $k^{F_i}=-\zeta \second_i$, where $\zeta\geq0$ is positive at a point where $\second_i\ne0$. Thus $\lambda_{g+tk}$ is positive for small $t>0$. This also contradicts Proposition \ref{prop:spectralDihedral}.
	
	Now suppose that $\theta_{ij}(g)<\overbar\theta_{ij}$ for some points in the interior of a codimension two face $F_{ij}$. We pick
	$$k=\zeta(\nu_i^\flat\otimes\nu_j^\flat+\nu_j^\flat\otimes\nu_i^\flat),$$
	where we extend the normals smoothly and take $\zeta\geq0$ supported near such a point and positive there, with $\theta_{ij}(g)<\overbar\theta_{ij}$ on $F_{ij}\cap\supp\zeta$.
	Since $\langle\nu_i,\nu_j\rangle=-\cos\theta_{ij}(g)$, we have
	\begin{equation}
		(k(\nu_i,\nu_i)+k(\nu_j,\nu_j))\cos\theta_{ij}(g)+2k(\nu_i,\nu_j)=2\zeta\sin^2\theta_{ij}(g).
	\end{equation}
	Consequently, at $t=0$,
	\begin{equation}
				\operatorname{vol}_g(M)\frac{d\lambda_{g+tk}}{dt}=-2\int_{F_{ij}}\zeta \sin\theta_{ij}d\mathcal H^{n-2}_g<0.
	\end{equation}
	Therefore, when $t<0$ is sufficiently close to zero, we still have $\theta_{ij}(g+tk)<\overbar\theta_{ij}$ on $F_{ij}\cap\supp\zeta$, but $\lambda_{g+tk}>0$. 
	This contradicts Proposition \ref{prop:spectralDihedral}.
\end{proof}

\subsection{Variation of the map}
In this subsection, we apply a variation of the vectors $N_i$. It is worth mentioning that deforming the $N_i$'s may break the angle comparison condition. To deal with this, we apply the smoothing procedure in Proposition \ref{prop:smoothing-t-error} and the deformation together so that a positive bottom spectrum appears, provided that the codimension two identity \eqref{eq:angleSum} fails. This identity implies the compatibility of a prescribed Neumann boundary condition, which we will give in the next subsection. A key point is that during the deformation, the vectors $N_i(t)$ do not have to be the outer normals of a genuine polyhedron in $\R^n$.

\begin{lemma}\label{lemma:dichotomy2}
	Let $(M^n,g)$ be a compact connected polyhedral manifold and let $f\colon M\to P$ be a polyhedral map with non-zero degree. Assume that 
	$$\Sc(g)\geq 0,~H(g)\geq 0,\textup{ and }\theta_{ij}(g)\leq\overbar \theta_{ij}.$$
	For any face $F_i\subset M$, denote by $N_i$ the unit outer normal vector of the corresponding face of $P$, which is regarded as a constant function $F_i\to\sph^{n-1}$.
	Then we have $\operatorname{Ric}_g=0$, $\second_i=0$, $\theta_{ij}(g)=\overbar \theta_{ij}$, and for any face $F_i$ we have
	\begin{equation}\label{eq:angleSum}
			\sum_j\int_{F_{ij}}\frac{N_j+\cos\theta_{ij}(g)\cdot N_i}{\sin\theta_{ij}(g)}=0\in\R^n,
	\end{equation}
	summing over all codimension two faces attached to $F_i$.

	More generally, \eqref{eq:angleSum} holds in $\R^m$ for a map to $P^m$ if the corresponding dihedral angles agree, $\Sc(g)=\sigma$ is constant, $H(g)=0$, and $\lambda_{\varepsilon,f_{\varepsilon,t}}\leq\sigma$ for some fixed $A>0$ and all sufficiently small $\varepsilon$ and all sufficiently small smooth deformations of the $N_i$.
\end{lemma}
\begin{proof}
	By Lemma \ref{lemma:RicIITheta} and the proof of Proposition \ref{prop:spectralDihedral}, it suffices to prove the more general assertion. Indeed, in the first case $\sigma=0$ and $\deg f_{\varepsilon,t}=\deg f\ne0$ by Proposition \ref{prop:smoothing-t-error}.
	Assume that the equality is not true for some face $F_i$. Then there exists a unit vector $a\in\R^m$ such that
	\begin{equation}
		\sum_j\int_{F_{ij}} \frac{\langle N_j,a\rangle-\langle N_i,N_j\rangle\langle N_i,a \rangle }{\sin\theta_{ij}(g)}=c_0>0.
	\end{equation}
	Let $r$ be the distance to the codimension three skeleton of $M$. For a given $\delta>0$, we deform the vector field $N_i$ by 
	\begin{equation}
		N_i(t)=\frac{N_i+t\chi_\delta a}{|N_i+t\chi_\delta a|},
	\end{equation}
	where $\chi_\delta$ is a smooth cut-off function near $F_i$ that is equal to zero for $r<\delta$, equal to one for $r>3\delta$, and $C\delta^{-1}$-Lipschitz. The other vector fields remain unchanged.
	
	We assume that $\delta>0$ is sufficiently small that
	\begin{equation}
		P_\delta\coloneqq \sum_j\int_{F_{ij},r\geq 3\delta} \frac{\langle N_j,a\rangle-\langle N_i,N_j\rangle\langle N_i,a \rangle }{\sin\theta_{ij}(g)}\geq c_0/2>0.
	\end{equation}
	Choose $3\delta$ to be a differentiability point of the sublevel volumes of $r$ on all $F_{ij}$.
	
	Denote by $\pi-\overbar\theta_{ij,t}$ the angle between $N_i(t)$ and $N_j(t)$ along $F_{ij}$, while $\overbar\theta_{ij,t}$ is the virtual dihedral angle made by $N_i(t)$ and $N_j(t)$. Let us first compute the derivative of $ \overbar\theta_{ij,t}$ at $t=0$ and $\chi_\delta=1$. In this case, since $$-\cos\overbar\theta_{ij,t}=\langle N_i(t),N_j\rangle,$$ we have
	\begin{equation}
		\overbar\theta'_{ij,0}\sin\overbar\theta_{ij}=\langle a-N_i\langle N_i,a\rangle, N_j\rangle.
	\end{equation}
	Thus
	\begin{equation}
		\overbar\theta'_{ij,0}=\frac{\langle N_j,a\rangle-\langle N_i,N_j\rangle\langle N_i,a \rangle }{\sin\theta_{ij}(g)}.
	\end{equation}

	From now on, unspecified positive constants are denoted by $C$. They may vary from line to line, but are all independent of $\varepsilon,t$. We always assume that $t$ and $\varepsilon$ are far smaller than $\delta$.

	Construct the smoothing $M_\varepsilon$ and the map $f_t=f_{\varepsilon,\delta,t}$ as in Proposition \ref{prop:smoothing-t-error}. We denote $f_0=f_{\varepsilon,\delta,0}$, which coincides with the smoothing in Proposition \ref{prop:smoothing}. We also note that $f_0=f_t$ outside a $C\varepsilon$-neighborhood of the given face $F_i$.
	
	Subtracting $\sigma\int_{M_\varepsilon}u^2$ from the energy, we define
	\begin{equation*}
		\begin{split}
			Q(u)=&Q_{\varepsilon,\delta,t}(u)=A\int_{M_\varepsilon} |\nabla u|^2 
			+2\int_{\partial M_\varepsilon} (H(g_\varepsilon)-\|df_t\|_\tr)u^2\\
			=&A\int_{M_\varepsilon} |\nabla u|^2 
			+2\int_{\partial M_\varepsilon} (H(g_\varepsilon)-\|df_0\|_\tr)u^2+2\int_{\partial M_\varepsilon} (\|df_0\|_\tr-\|df_t\|_\tr)u^2
		\end{split}
	\end{equation*}
	
	We first compute the last integral with respect to the function $1$ for $t>0$. 
	\begin{itemize}
		\item Assume that $r\geq 3\delta$, where $\chi_\delta=1$. In the model case, the integral of $\|df_t\|_\tr$ is equal to the turning angle between $N_i(t)$ and $N_j(t)$. The integral across the rounding differs by $O(\varepsilon)$. Indeed, at fixed $\xi=h_i-h_j$, both $h_i,h_j$ are constant, so projection onto $F_{ij}$ has Jacobian $1+O(\varepsilon)$. In these coordinates the derivatives of $s$ along the slice are bounded and $\partial_\xi s\geq-C$ by monotonicity of the weight in Step 2 of Section \ref{sec:smoothing}. Thus $\int|\partial_\xi s|\,d\xi=1+O(\varepsilon)$ and the assertion follows by coarea. Therefore,
		\begin{equation}
			\begin{split}
				&\int_{\partial M_\varepsilon,r>3\delta}(\|df_0\|_\tr-\|df_t\|_\tr)=-\sum_j\int_{F_{ij},r>3\delta}(\overbar\theta_{ij}-\overbar\theta_{ij,t})+O(\varepsilon)\\
				=&t\cdot \sum_{j}\int_{F_{ij},r>3\delta}
				\frac{\langle N_j,a\rangle-\langle N_i,N_j\rangle\langle N_i,a \rangle }{\sin\theta_{ij}(g)}
				+O(\varepsilon)+O(t^2).
			\end{split}
		\end{equation}
		\item Assume that $\delta\leq r\leq 3\delta$. Here $\|df_t\|_\tr$ has a contribution from $d\chi_\delta$, which is at most $C\cdot t\delta^{-1}$. The volume of this region is at most $O(\delta^2)$. The change in angular velocity is at most $Ct/\varepsilon$ on the rounded part, whose area here is $O(\varepsilon\delta)$. Indeed, cover $S_3$ by $O(\delta^{3-n})$ balls of radius $\delta$, and $S_2$ in each enlarged ball by $O((\delta/\varepsilon)^{n-2})$ balls of radius $\varepsilon$. Therefore, for $t>0$,
		\begin{equation}
			\int_{\partial M_\varepsilon,\delta\leq r\leq 3\delta}|\|df_0\|_\tr-\|df_t\|_\tr|\leq C_0\delta t.
		\end{equation}
		Here $C_0>0$ is a constant. So we pick $\delta>0$ so that $P_\delta/2-C_0\delta>0$. From now on, since $\delta$ is fixed, the constant $C$ may depend on $\delta$.
		\item Assume that $r<\delta$. Here $N_i(t)\equiv N_i$, so $f_0=f_t$.
	\end{itemize}
	To summarize, we have obtained that
	\begin{equation}
		\int_{\partial M_\varepsilon}(\|df_0\|_\tr-\|df_t\|_\tr)\geq \frac 1 2tP_\delta-Ct^2-C\varepsilon.
	\end{equation}
	It also follows from the proof that
	\begin{equation}
		\int_{\partial M_\varepsilon}|\|df_0\|_\tr-\|df_t\|_\tr|\leq Ct+C\varepsilon.
	\end{equation}
	
	Now we estimate $Q(u)$ for a general $L^2$-normalized $H^1$-function $u$. Write $u=c+v$, where $c$ is a constant and $v$ has vanishing average. Since
	\begin{equation}
		\|u\|^2=\|c\|^2+\|v\|^2=1,
	\end{equation}
	we have
	\begin{equation}
		c^2=(\operatorname{vol}(M_\varepsilon))^{-1}\Big(1-\int_{M_\varepsilon}v^2\Big).
	\end{equation}
	Therefore,
	\begin{equation}\label{eq:3.27}
		\begin{split}
			Q(c+v)=&A\int_{M_\varepsilon}|\nabla v|^2
			+2\int_{\partial M_\varepsilon}(H(g_\varepsilon)-\|df_0\|_\tr)u^2
			\\&+2(\operatorname{vol}(M_\varepsilon))^{-1}\int_{\partial M_\varepsilon}(\|df_0\|_\tr-\|df_t\|_\tr)
			\\
			&-2(\operatorname{vol}(M_\varepsilon))^{-1}\int_{\partial M_\varepsilon}(\|df_0\|_\tr-\|df_t\|_\tr)\cdot\int_{M_\varepsilon}v^2\\
			&+2\int_{\partial M_\varepsilon}(\|df_0\|_\tr-\|df_t\|_\tr)v^2+2\int_{\partial M_\varepsilon}(\|df_0\|_\tr-\|df_t\|_\tr)2cv.
		\end{split}
	\end{equation}
	
	We now estimate each term of \eqref{eq:3.27}.
	\begin{itemize}
		\item Put $h=(H(g_\varepsilon)-\|df_0\|_\tr)_-$. By Section \ref{sec:smoothing}, $h\leq C(1_{\Delta_\varepsilon}+h_{\varepsilon,L})$. Thus $\int_{\partial M_\varepsilon}h\leq C\sqrt\varepsilon$, since the $s$-neighborhood of $S_k$ on $\partial M_\varepsilon$ has area $O(s^{k-1})$ by the uniform graph bounds. Applying Proposition \ref{prop:smoothing} to $v$ and using $|c|\leq C$ and the uniform Poincar\'e inequality, we have
		\begin{equation}
			\int_{\partial M_\varepsilon}hu^2\leq 2\int_{\partial M_\varepsilon}h(c^2+v^2)\leq C\sqrt\varepsilon+\frac{C}{\sqrt{|\log\varepsilon|}}\int_{M_\varepsilon}|\nabla v|^2.
		\end{equation}
		\item For the second line, we apply the previous computation
		\begin{equation}
			2\int_{\partial M_\varepsilon}(\|df_0\|_\tr-\|df_t\|_\tr)\geq tP_\delta-Ct^2-C\varepsilon.
		\end{equation}
		\item For the third line, we apply the uniform Poincar\'e inequality:
		\begin{equation}
			\int_{M_\varepsilon}v^2\leq C\int_{M_\varepsilon}|\nabla v|^2,
		\end{equation}
		and recall
		\begin{equation}
			\int_{\partial M_\varepsilon}|\|df_0\|_\tr-\|df_t\|_\tr|\leq Ct+C\varepsilon.
		\end{equation}
		\item For the first term in the fourth line, we use $|\|df_0\|_\tr-\|df_t\|_\tr|\leq Ct(1+\varepsilon^{-1}1_{\{\rho\leq\varepsilon\}})$ and Lemma \ref{lem:ridge-trace} to obtain
		\begin{equation}
			\int_{\partial M_\varepsilon}|\|df_0\|_\tr-\|df_t\|_\tr|v^2\leq C|t\log\varepsilon|\int_{M_\varepsilon}|\nabla v|^2
		\end{equation}
		\item For the second term in the fourth line, we apply the Cauchy--Schwarz inequality:
		\begin{equation}
			\begin{split}
				&4|c|\int_{\partial M_\varepsilon}|(\|df_0\|_\tr-\|df_t\|_\tr)v|\\
				\leq&C\sqrt{\int_{\partial M_\varepsilon}|\|df_0\|_\tr-\|df_t\|_\tr|\int_{\partial M_\varepsilon}|\|df_0\|_\tr-\|df_t\|_\tr|v^2}\\
				\leq& C\sqrt{(t+\varepsilon)|t\log\varepsilon|\int_{M_\varepsilon}|\nabla v|^2}\\
				\leq& \frac{1}{10}A\int_{M_\varepsilon}|\nabla v|^2+
				Ct^2|\log\varepsilon|^2+Ct|\varepsilon\log\varepsilon|.
			\end{split}
		\end{equation}
	\end{itemize}	
	
	To summarize, we obtain that
	\begin{equation}
		\begin{split}
			Q(u)\geq& \frac{tP_\delta}{\operatorname{vol}(M_\varepsilon)}-C\Big(t^2+\varepsilon+t^2|\log\varepsilon|^2+t|\varepsilon\log\varepsilon|+\sqrt{\varepsilon}\Big)\\
			&+\Big(\frac A2-C(\frac{1}{\sqrt{|\log\varepsilon|}}+t+\varepsilon+|t\log\varepsilon|)\Big)\int_{M_\varepsilon}|\nabla v|^2.
		\end{split}
	\end{equation}
	
	If we take $\varepsilon=t^{100}$, then
	\begin{equation}
		Q(u)\geq \frac{tP_\delta}{\operatorname{vol}(M)}-o(t).
	\end{equation}
	This leads to $\lambda_{\varepsilon,f_t}>\sigma$, a contradiction.
\end{proof}

\subsection{Solvability of the Neumann equation}
To complete the proof of the rigidity part of Theorem \ref{thm:dihedralRigidity}, we will construct harmonic coordinates on $(M,g)$ with prescribed Neumann boundary data. In this subsection, as a preparation, we discuss the solvability of such Neumann problems on a polyhedral manifold.

Let $(M,g)$ be a compact connected infinitesimally convex polyhedral manifold. For any codimension one face $F_i$, we denote by $\nu_i$ its unit outer normal. We attach a constant $c_i$ to $F_i$, and consider the Neumann problem
\begin{equation}\label{eq:Neumann}
	\Delta u=0,\textup{ and }\nu_i(u)=c_i
\end{equation}
in the space of functions in $H^1(M)$ with zero mean. Clearly, a necessary condition for the existence of the solution is that the prescribed Neumann data have zero mean, namely
\begin{equation}
	\sum_i\int_{F_i}c_i=0.
\end{equation}
In this case, the existence of the solution is deduced from the weak equation
\begin{equation}
	0=\int_M\langle \nabla u,\nabla \varphi\rangle-\sum_i\int_{F_i}\varphi c_i
\end{equation}
for all smooth test functions $\varphi$, by the trace and Poincar\'e inequalities.

We give the following regularity result on polyhedral manifolds. See \cite{Grisvard} for classical results on the $H^2$-regularity of harmonic functions with prescribed Neumann data. We give the proof here for completeness.
\begin{lemma}\label{lemma:H2Neumann}
	Suppose that all faces of $M$ are totally geodesic, and the dihedral angles are constant on each codimension two face. Let $u$ be the $H^1$-solution to \eqref{eq:Neumann} with zero mean. Then $u\in H^2(M)$, which is the completion of smooth functions on $M$ with respect to the $H^2$-norm. 
\end{lemma}
\begin{proof}
		In fact, on each codimension two face $F_{ij}$, the constancy of the angle follows from the fact that both codimension one faces are totally geodesic.
	
	Let us consider the model space in $\R^2$, a convex sector with angle $0<\theta<\pi$. In polar coordinates, the region is $r\geq 0$ and $0\leq \phi\leq \theta$. The two faces $F_1$ and $F_2$ are $\phi=0$ and $\phi=\theta$, respectively, with $\nu_1=(0,-1)$ and $\nu_2=(-\sin\theta,\cos\theta)$. Consider the signed distance functions
	\begin{equation}
		d_1=-y\textup{ and }d_2=-x\sin\theta+y\cos\theta.
	\end{equation}
	We set
	\begin{equation}
		w^0(x,y)=\frac{1}{\sin^2\theta} \big((c_1+\cos\theta c_2)d_1+(c_2+\cos\theta c_1)d_2\big),
	\end{equation}
	which satisfies
	\begin{equation*}
		\nu_1(w^0)=\frac{(c_1+\cos\theta c_2)+(c_2+\cos\theta c_1)(-\cos\theta)}{\sin^2\theta}=c_1,
	\end{equation*}
	\begin{equation*}
		\nu_2(w^0)=\frac{(c_1+\cos\theta c_2)(-\cos\theta)+(c_2+\cos\theta c_1)}{\sin^2\theta}=c_2,
	\end{equation*}
	as desired.
	
	Now we consider the corresponding function on $M$. Near the interior of any codimension two face $F_{ij}$, we consider the smooth signed distance functions $X_i$ and $X_j$ of the smooth extensions of $F_i$ and $F_j$. Thus $X_i=0$ on $F_i$, and $\nabla X_i=\nu_i$ on $F_i$. Therefore, on $F_{ij}$, since both faces are totally geodesic, we have $\operatorname{Hess}(X_i)=\operatorname{Hess}(X_j)=0$. In particular, the gradient of the function $\langle \nabla X_i,\nabla X_j\rangle$ vanishes on $F_{ij}$. Consequently, 
	\begin{equation}
		\cos\theta_{ij}+\langle \nabla X_i,\nabla X_j\rangle=O(\rho_{ij}^2),
	\end{equation}
	where $\rho_{ij}$ denotes the distance function to $F_{ij}$. This estimate is crucial. In fact, without total geodesicity, even if the angle is constant, we only have an $O(\rho_{ij})$-error. The assumption that the faces are totally geodesic gives an upgrade, which we use to prove the $H^2$-regularity.
	
	It then follows that
	\begin{equation}
		\begin{cases}
			\nu_i(X_i)=1,~\nu_i(X_j)=-\cos\theta_{ij}+O(\rho_{ij}^2)&\textup{ on }F_i\\
			\nu_j(X_j)=1,~\nu_j(X_i)=-\cos\theta_{ij}+O(\rho_{ij}^2)&\textup{ on }F_j\\
		\end{cases}
	\end{equation}
	We now modify the coordinate functions so that the above equalities hold without errors.
	
	Parametrize a small neighborhood of an interior point $p$ of a codimension two face $F_{ij}$ by $X_i$, $X_j$, and $Z\in F_{ij}$, where $Z$ is the nearest point on the smooth extension $\{X_i=X_j=0\}$.
	Consider the smooth functions
	$$\alpha_i(X_i,X_j,Z)=-(\cos\theta_{ij}+\langle \nabla X_i,\nabla X_j\rangle)_{(0,X_j,Z)}$$
	and
	$$\alpha_j(X_i,X_j,Z)=-(\cos\theta_{ij}+\langle \nabla X_i,\nabla X_j\rangle)_{(X_i,0,Z)}.$$
	For example, on $F_i$, we have 
	\begin{itemize}
		\item $\alpha_j(0,X_j,Z)=-(\cos\theta_{ij}+\langle \nabla X_i,\nabla X_j\rangle)_{(0,0,Z)}=0$,
		\item $\nu_i(\alpha_j)(0,X_j,Z)=0$, since $\alpha_j=O(X_i^2)$.
	\end{itemize}
	
	Set
	\begin{equation}
		\hat X_i=X_i+X_j\alpha_j,\textup{ and }\hat X_j=X_j+X_i\alpha_i.
	\end{equation}
	Therefore on $F_i$, we have
	$$\nu_i(\hat X_i)=1+\nu_i(X_j)\alpha_j+X_j\nu_i(\alpha_j)=1$$
	and
	$$\nu_i(\hat X_j)=\langle\nabla X_i,\nabla X_j\rangle+\nu_i(X_i)\alpha_i+X_i\nu_i(\alpha_i)=-\cos\theta_{ij}.$$
	Similarly, on $F_j$, we have $\nu_j(\hat X_j)=1$ and $\nu_j(\hat X_i)=-\cos\theta_{ij}$. In particular, by the inverse function theorem, $(\hat X_i,\hat X_j,Z)$ is also a local coordinate system near $p$. Now, as in the model case, we define
	\begin{equation}
		w_{ij}=\frac{1}{\sin^2\theta_{ij}}\Big((c_i+\cos\theta_{ij}c_j)\hat X_i+(c_j+\cos\theta_{ij}c_i)\hat X_j\Big),
	\end{equation}
	which satisfies exactly the Neumann boundary condition on each face near $p$ and vanishes on $F_{ij}$.
	
	Now we use a partition of unity. Fix a small constant $R>0$. Let $M^\dagger$ be a smooth open manifold containing $M$ isometrically. We extend the faces $F_i$ slightly in $M^\dagger$. For each face $F_i$, there is clearly a smooth function $w_i=c_i X_i$ near $F_i$ such that $\nu_i(w_i)=c_i$. For each codimension two face $F_{ij}$, by the previous construction, we obtain local smooth functions $w_{ij}$ such that $\nu_i(w_{ij})=c_i$ and $\nu_j(w_{ij})=c_j$ near $F_{ij}^\circ$. 
	
	Denote by $r$ the distance function to the codimension three skeleton $S_3$ of $M$ and put $s=\min\{R,r\}$. We use a smooth partition of unity $\psi_0$, $\psi_i$, $\psi_{ij}$ on $M\setminus S_3$, allowing repeated indices, such that the following hold.
	\begin{itemize}
		\item The support of $\psi_0$ is contained in the interior of $M$.
		\item Each $\psi_i$ is supported in a ball of radius $b s(p)$ centered at $p\in F_i$ meeting no other face of codimension one.
		\item Each $\psi_{ij}$ is supported in a ball of radius $a s(p)$ centered at $p\in F_{ij}^\circ$ meeting only $F_i$ and $F_j$ among the codimension one faces.
		\item All functions sum up to one and have vanishing normal derivative.
	\end{itemize}
	Indeed, take maximal disjoint balls of radii $as(p)/10$ centered on the interiors of the codimension two faces. Their triple dilates cover these faces, and the tenfold dilates meet only the two incident faces for small $a$ by Section \ref{sec:smoothing}. Outside the triple dilates the distance to the codimension two skeleton is at least $cs(p)$. Repeat there on $\partial M$ with $b$ sufficiently small. The dilates have bounded overlap since intersecting balls have comparable radii. Use radial cutoffs equal to one on the triple dilates and supported in the fivefold dilates. Their normal derivatives vanish by total geodesicity and the Gauss lemma, since short geodesics in either face starting at $F_{ij}$ cannot cross the totally geodesic $F_{ij}$ again. Complete the cover by an interior cutoff and normalize.
	We emphasize that the functions above may not be smooth near the codimension three skeleton. By construction, for each cut-off $\psi$ we have
	$$|\nabla\psi|\leq \frac{C}{s},~|\nabla^2\psi|\leq \frac{C}{s^2}.$$
	These charts have uniform bounds by transversality up to $\partial F_{ij}$, and $Z\in F_{ij}^\circ$ on the indicated balls for small $a$.
	
	Now we define
	\begin{equation}
		w=\sum_i\psi_iw_i+\sum_{ij} \psi_{ij}w_{ij},
	\end{equation}
	on $M\setminus S_3$. We claim that $w\in H^2(M)$. In fact, since $S_3\subset\partial M$ and $M$ is a Lipschitz domain, it suffices to show that the $H^2$-norm of $w$ is finite. Note that
	\begin{equation}
		\nabla^2(\psi_{ij}w_{ij})=\psi_{ij}\nabla^2w_{ij}+d\psi_{ij}\otimes dw_{ij}+dw_{ij}\otimes d\psi_{ij}+\nabla^2\psi_{ij}\cdot w_{ij}.
	\end{equation}
	\begin{itemize}
		\item $\psi_{ij}\nabla^2w_{ij}$ is uniformly bounded by construction.
		\item Since $\nabla w_{ij}$ is uniformly bounded and $|\nabla\psi_{ij}|\leq \frac{C}{s}$, we have
		$$|d\psi_{ij}\otimes dw_{ij}|^2\leq \frac{C_1}{s^2},$$
		whose integral near $S_3$ is finite since the $t$-neighborhood of $S_3$ has volume $O(t^3)$.
		\item Recall that $w_{ij}=0$ on $F_{ij}$. Therefore, on the support of $\psi_{ij}$,
		$$|w_{ij}(x)|\leq C_2\dist(x,F_{ij})\leq C_2s(x).$$
		Therefore
		$$|\nabla^2\psi_{ij}\cdot w_{ij}|^2\leq C_3\Big(s\cdot \frac{1}{s^2}\Big)^2=\frac{C_3}{s^2},$$
		whose integral near $S_3$ is finite.
	\end{itemize}
	The same estimates hold for $\psi_iw_i$ since $w_i=0$ on $F_i$. To summarize, we have obtained a function $w\in H^2(M)$, satisfying $\nu_i(w)=c_i$ on each face $F_i$.
	
	Subtracting a constant, we may assume that $w$ has zero mean. Now it suffices to show that $u-w\in H^2(M)$, where $\Delta(u-w)=-\Delta w$ and	 $\nu_i(u-w)=0$ on each face $F_i$. This equation is understood in the weak sense, namely
	\begin{equation}
		\int_M\varphi(\Delta w)=\int_M\langle\nabla(u-w),\nabla\varphi\rangle.
	\end{equation}
	For the corresponding result on convex domains, see \cite{Grisvard}. We give the proof here for completeness.
	
	Let $M_\varepsilon$ be a smooth approximation of $M$ as in the construction of Proposition \ref{prop:smoothing}. In particular, $M_\varepsilon$ is a submanifold of $M$, and
	$$\second_{\partial M_\varepsilon}\geq -C_4 g$$
	for some $C_4>0$ independent of $\varepsilon$. Note that the average of $\Delta w$ on $M$ is zero, but its average on $M_\varepsilon$ may not be zero. We denote
	$$q_\varepsilon=(\Delta w)|_{M_\varepsilon}-\frac{1}{\operatorname{vol}(M_\varepsilon)}\int_{M_\varepsilon}\Delta w,$$
	whose average on $M_\varepsilon$ is zero. Let $v_\varepsilon$ be the solution to $\Delta v_\varepsilon=-q_\varepsilon$ with mean zero and homogeneous Neumann boundary condition on $M_\varepsilon$. By smooth boundary regularity, $v_\varepsilon\in H^2(M_\varepsilon)$. By the Reilly formula on $M_\varepsilon$, applied first to smooth data and then by approximation in $L^2$, we have
	\begin{equation*}
		\int_{M_\varepsilon}\Big((\Delta v_\varepsilon)^2-|\operatorname{Hess}(v_\varepsilon)|^2-\operatorname{Ric}_g(\nabla v_\varepsilon,\nabla v_\varepsilon)\Big)=\int_{\partial M_\varepsilon}\second_{\partial M_\varepsilon}(\nabla^{\partial M_\varepsilon}v_\varepsilon,\nabla^{\partial M_\varepsilon}v_\varepsilon).
	\end{equation*}
	Therefore,
	\begin{equation}
		\int_{M_\varepsilon}|\operatorname{Hess}(v_\varepsilon)|^2\leq \|q_\varepsilon\|^2_{L^2(M_\varepsilon)}+C_5(\|\nabla v_\varepsilon\|_{L^2(M_\varepsilon)}^2+\int_{\partial M_\varepsilon}|\nabla v_\varepsilon|^2).
	\end{equation}
	By the uniform trace inequality \eqref{eq:uniform-trace} on $M_\varepsilon$, for any $\delta>0$, there exists $C_\delta>0$ independent of $\varepsilon$, such that for any $H^1$-function $\psi$ on $M_\varepsilon$, we have
	\begin{equation}
		\int_{\partial M_\varepsilon}|\psi|^2\leq \delta \int_{M_\varepsilon}|\nabla\psi|^2+C_\delta \int_{M_\varepsilon}|\psi|^2.
	\end{equation}
	Taking $\delta=1/(2C_5)$ and $\psi=|\nabla v_\varepsilon|$, we obtain
	\begin{equation}
		\int_{M_\varepsilon}|\operatorname{Hess}(v_\varepsilon)|^2\leq 2\|q_\varepsilon\|^2_{L^2(M_\varepsilon)}+2(C_5+C_5C_\delta)\|\nabla v_\varepsilon\|_{L^2(M_\varepsilon)}^2.
	\end{equation}
	By construction and the uniform Poincar\'e inequality, $\|\nabla v_\varepsilon\|_{L^2(M_\varepsilon)}$ is bounded by $C\|q_\varepsilon\|_{L^2(M_\varepsilon)}$. Therefore, there exists $C_6>0$ such that
		\begin{equation}
		\int_{M_\varepsilon}|\operatorname{Hess}(v_\varepsilon)|^2\leq C_6\int_M|\Delta w|^2
	\end{equation}
	for $\varepsilon$ sufficiently small. In particular, $v_\varepsilon$ is uniformly bounded in $H^2(M_\varepsilon)$. After extending $v_\varepsilon$, $\nabla v_\varepsilon$ and $\nabla^2v_\varepsilon$ separately by zero to $M$ and taking a subsequence, we see by testing in $M^\circ$ that their weak $L^2$-limits are $v$, $\nabla v$ and $\nabla^2v$ for some $v\in H^2(M)$. Passing to the limit in the weak equation with test functions in $H^1(M)$, we obtain that $v$ has zero mean, $\nu_i(v)=0$, and $\Delta v=-\Delta w$ in the $H^1$-weak sense. Thus $v=u-w$, hence $u\in H^2(M)$.
\end{proof}

\begin{corollary}\label{coro:Bochner}
		Suppose that $(M,g)$ is Ricci-non-negative and all faces of $M$ are totally geodesic. Let $u$ be the $H^2$-solution to \eqref{eq:Neumann} with zero mean. Then
		$$-\int_M|\operatorname{Hess}(u)|^2\geq \sum_ic_i\sum_j\operatorname{vol}(F_{ij})\frac{\cos\theta_{ij}~c_i+c_j}{\sin\theta_{ij}}.$$
\end{corollary}
\begin{proof}
	A priori, we cannot apply the Reilly formula to the $H^1$-solution $u$ in \eqref{eq:Neumann}. But now, since we have shown that $u\in H^2(M)$, we can apply the Reilly formula by approximation.

	Let $w$ be as in Lemma \ref{lemma:H2Neumann}. Approximate $\nabla(u-w)$ in $H^1$ by smooth tangent fields $Y_k$ vanishing near the codimension two skeleton. Indeed, truncate radially and cut off logarithmically between distances $t^2$ and $t$ from the skeleton, at Dirichlet cost $O(1/|\log t|)$ for each truncation. Then use smooth approximation in boundary charts, preserving the zero normal trace.
	
	For $Z=\nabla w+Y_k$, the field $(\operatorname{div}Z)Z-\nabla_ZZ$ has divergence $(\operatorname{div}Z)^2+|dZ^\flat|^2-|\nabla Z|^2-\operatorname{Ric}_g(Z,Z)$ and flux $c_i(\Delta^{F_i}w+\operatorname{div}_{F_i}Y_k)$ on $F_i$. The divergence term on $F_i$ integrates to zero. Cutting off within distance $\delta$ of $S_3$ here and in Stokes' formula below costs $O(\delta)$ since $|\nabla w|\leq C$ and $|\nabla^2w|\leq C/s$. Letting $k\to\infty$, we have
	\begin{equation*}
		\int_M ((\Delta u)^2-|\operatorname{Hess}(u)|^2-\operatorname{Ric}_g(\nabla u,\nabla u))=\sum_i c_i\int_{F_i}\Delta^{F_i}w.
	\end{equation*}
	Plugging in the assumptions for $g$ and $u$, we obtain
	\begin{equation}
		-\int_M |\operatorname{Hess}(u)|^2\geq 
		\sum_ic_i\int_{F_i}\Delta^{F_i}w.
	\end{equation}
	By the Stokes formula on $F_i$, we have
	\begin{equation}
		\int_{F_i}\Delta^{F_i}w=\sum_j\int_{F_{ij}}\nu_{i,j}(w),
	\end{equation}
	where $\nu_{i,j}$ is the unit outer normal vector of $F_{ij}$ inside $F_i$. Recall that
	\begin{equation}
		\nu_{i,j}=\frac{\cos\theta_{ij}~\nu_i+\nu_j}{\sin\theta_{ij}}.
	\end{equation}
	Therefore,
	\begin{equation}
		\int_{F_i}\Delta^{F_i}w=\sum_{j}\int_{F_{ij}}\frac{\cos\theta_{ij}~c_i+c_j}{\sin\theta_{ij}}.
	\end{equation}
	This finishes the proof.
\end{proof}

\subsection{Completing the dihedral rigidity}
In this subsection, we finish the proof of Theorem \ref{thm:dihedralRigidity}.

Recall that in Theorem \ref{thm:dihedralRigidity} we equip each face $F_i$ with a constant unit vector $N_i$, which is the outer unit normal vector of the corresponding face of $P$. The comparison of dihedral angles implies
\begin{equation}
	\langle\nu_i,\nu_j\rangle\leq \langle N_i, N_j\rangle.
\end{equation}

To deduce that $M$ is a Euclidean polyhedron, we find harmonic coordinates that resemble the Euclidean coordinates. Let $\{e_k\}_{1\leq k\leq n}$ be the standard orthonormal basis for $\R^n$. On the Euclidean polyhedron $P\subset \R^n$, the unit outer normal vector of the face corresponding to $F_i$ is $N_i$, and the directional derivative of the $k$-th coordinate function $x_k$ in the direction $N_i$ is equal to $\langle N_i,e_k\rangle$. In other words, the harmonic function $x_k$ on $\R^n$ satisfies the Neumann equation on $P$
\begin{equation}
	\begin{cases}
		\Delta^{\R^n}x_k=0\\
		N_i(x_k)=\langle N_i,e_k\rangle\textup{ on the corresponding face of $P$}.
	\end{cases}
\end{equation}

 Therefore, we seek harmonic functions on $M$ by solving
\begin{equation}
	\begin{cases}
		\Delta u_k=0\\
		\nu_i(u_k)=\langle N_i,e_k\rangle\textup{ on $F_i$}.
	\end{cases}
\end{equation}
A necessary condition for the existence of the solution is that the prescribed Neumann data have zero mean, namely
\begin{equation}
	\sum_i\int_{F_i}\langle N_i,e_k\rangle=0,~\forall k=1,\ldots,n,
\end{equation}
or equivalently
\begin{equation}
	\sum_i\int_{F_i} N_i=0\in\R^n.
\end{equation}
The following lemma reduces this codimension one equality to a codimension two equality.
\begin{lemma}\label{lemma:avergeNormal}
	Let $(M^n,g)$ be a compact connected infinitesimally convex polyhedral manifold with at least one codimension two face. Let $N_i$ be a constant unit vector in $\R^m$ on $F_i$. Assume that $(M,g)$ is Ricci-non-negative and all its codimension one faces are totally geodesic. If  
	\begin{equation*}
		\sum_j\int_{F_{ij}}\frac{N_j+\cos\theta_{ij}\cdot N_i}{\sin\theta_{ij}}=0\in\R^m,
	\end{equation*}
	for any face $F_i$,
	then
	$$	\sum_i\int_{F_i} N_i=0\in\R^m.$$
	Moreover, for each $a\in\R^m$, the harmonic function $u$ with zero mean and $\nu_i(u)=\langle N_i,a\rangle$ on $F_i$ satisfies $\operatorname{Hess}(u)=0$.
\end{lemma}
\begin{proof}
	For any vector $a\in\R^m$, we write $h_i=\langle N_i,a\rangle$. Now our assumption is that
	\begin{equation}
		\sum_j\int_{F_{ij}}\frac{h_j+\cos\theta_{ij}\cdot h_i}{\sin\theta_{ij}}=0.
	\end{equation}
	Summing over all $i$, we obtain, with $\sum_{ij}$ denoting the sum over ordered pairs,
	\begin{equation*}
		0=\sum_{ij}\!\int_{F_{ij}}\frac{h_j+\cos\theta_{ij}\cdot h_i}{\sin\theta_{ij}}=\sum_{ij}\!\int_{F_{ij}}\frac{h_i+\cos\theta_{ij}\cdot h_i}{\sin\theta_{ij}}=\sum_{ij}h_i\operatorname{vol}(F_{ij})\frac{1+\cos\theta_{ij}}{\sin\theta_{ij}}.
	\end{equation*}
	
	Denote by
	\begin{equation}
		\bar h=\frac{1}{\operatorname{vol}(\partial M)}\sum_i\operatorname{vol}(F_i)h_i
	\end{equation}
	the average of the $h_i$ on $\partial M$, and put $c_i=h_i-\bar h$. Then
	\begin{equation}
		\sum_j\int_{F_{ij}}\frac{c_j+\cos\theta_{ij}\cdot c_i}{\sin\theta_{ij}}=-\bar h\cdot \sum_j\operatorname{vol}(F_{ij})\frac{1+\cos\theta_{ij}}{\sin\theta_{ij}}.
	\end{equation}
	
	Now that the $c_i$ have zero mean on $\partial M$, there exists a harmonic function $u\in H^2(M)$ with $\nu_i(u)=c_i$ by Lemma \ref{lemma:H2Neumann}. Therefore, by Corollary \ref{coro:Bochner}, we have
	\begin{equation}
		\begin{split}
			&-\int_M|\operatorname{Hess}(u)|^2\geq
			-\bar h\sum_ic_i\sum_j\operatorname{vol}(F_{ij})\frac{1+\cos\theta_{ij}}{\sin\theta_{ij}}\\
			=&~\bar h^2\sum_i\sum_j \operatorname{vol}(F_{ij})\frac{1+\cos\theta_{ij}}{\sin\theta_{ij}}-\bar h\sum_i h_i\sum_j\operatorname{vol}(F_{ij})\frac{1+\cos\theta_{ij}}{\sin\theta_{ij}}\\
			=&\bar h^2\sum_{ij}\operatorname{vol}(F_{ij})\frac{1+\cos\theta_{ij}}{\sin\theta_{ij}}\geq 0.
		\end{split}
	\end{equation}
	Since $0<\theta_{ij}<\pi$ and there is at least one codimension two face, it follows that $\operatorname{Hess}(u)\equiv 0$ and $\bar h=0$.
\end{proof}

Lemma \ref{lemma:avergeNormal} explains why we need the identity \eqref{eq:angleSum} for codimension two faces in Lemma \ref{lemma:dichotomy2}. With the harmonic coordinates, we now prove the following lemma.

\begin{lemma}\label{lem:polyhedral-splitting}
Let $(M^n,g)$ be a compact connected polyhedral manifold with
$\operatorname{Ric}_g\geq0$ and totally geodesic codimension-one
faces. Let $f\colon M\to P$ be a polyhedral map to a compact convex
Euclidean polyhedron $P\subset\R^m$ of dimension $m\geq1$.
Suppose that $f^*\omega_P\ne0$, where $\omega_P$ is a generator of
$H^m(P,\partial P;\mathbb Q)$. Suppose also that the corresponding
dihedral angles agree and that \eqref{eq:angleSum} holds in $\R^m$.

Then $(M,g)$ is isometric to $Q\times L$, where $Q\subset\R^m$ is a
compact convex Euclidean polyhedron of dimension $m$, locally isometric to $P$, and $L$ is a
closed connected Riemannian manifold of dimension $n-m$.
\end{lemma}

\begin{proof}
First we show that $f(\partial M)=\partial P$. Since $P$ is
contractible, the connecting homomorphism
\[
    \widetilde H^{m-1}(\partial P;\mathbb Q)
    \longrightarrow H^m(P,\partial P;\mathbb Q)
\]
is an isomorphism. By naturality and $f^*\omega_P\ne0$, the
restriction of $f$ to $\partial M$ induces a nonzero map on reduced
cohomology in degree $m-1$. Hence $f|_{\partial M}$ is onto, since
the complement of any point of $\partial P$ is contractible. Thus
every face of $P$ occurs among $f(F_i)$, and the vectors $N_i$'s
span $\R^m$.

If $m\geq2$, there is at least one codimension-two face of $M$.
Otherwise, each component of $\partial M$ would be mapped into one
facet of $P$, contrary to the nonvanishing just proved. Applying
Lemma~\ref{lemma:avergeNormal} to the standard basis $e_1,\ldots,e_m$
of $\R^m$, we obtain functions $u_k$ such that
\begin{equation}\label{eq:parallel-coordinates}
    \operatorname{Hess}(u_k)=0,\qquad
    \nu_i(u_k)=\langle N_i,e_k\rangle\quad\text{on }F_i.
\end{equation}
The parallel gradients extend smoothly up to the boundary. 

For $m=1$ there are no codimension-two faces and both signs occur
among the $N_i=\pm1$. Solve \eqref{eq:Neumann} with $c_i=N_i-\bar h$,
where $\bar h$ is the boundary average of the $N_i$.
Corollary~\ref{coro:Bochner} gives $\operatorname{Hess}(u)=0$.
The same extension argument applies. The restriction of $u$ to each
$F_i$ is harmonic, hence constant since $F_i$ is closed. Thus
$|N_i-\bar h|=|\nabla u|$ is independent of $i$. The two signs give
$\bar h=0$, proving \eqref{eq:parallel-coordinates} with $u_1=u$ in this case as
well.

Put $U=(u_1,\ldots,u_m)$ and $w_i=\langle U,N_i\rangle$. Since
$F_i$ is totally geodesic, $w_i|_{F_i}$ has vanishing Hessian.
Moreover, $\nu_i(w_i)=1$, and along each codimension-two face
$F_{ij}$ the outer conormal derivative in $F_i$ is
\[
    \nu_{i,j}(w_i)=
    \frac{\langle N_i,N_j\rangle+\cos\theta_{ij}}{\sin\theta_{ij}}=0.
\]
Integrating by parts on $F_i$, we see that $w_i$ is constant there,
say $w_i=d_i$. Hence $\nabla w_i=\nu_i$ on $F_i$. Since the
gradients of the $u_k$ are parallel, the Gram matrix
$\mathcal G=(\langle\nabla u_k,\nabla u_\ell\rangle)_{k,\ell=1}^m$ is constant.
On $F_i$ we have
\[
    (\mathcal G N_i)_k=\langle\nabla u_k,\nabla w_i\rangle
    =\nu_i(u_k)=\langle e_k,N_i\rangle.
\]
As the $N_i$ span $\R^m$, we obtain $\mathcal G=I$. Thus the unit normal
$\nu_i$ of $F_i$ extends to the parallel unit vector field
\[
    \nabla w_i=\sum_{k=1}^m\langle N_i,e_k\rangle\nabla u_k
    \qquad\text{on }M.
\]
Consequently, for every pair $i,j$ we have
\begin{equation}\label{eq:all-face-angles}
    \langle\nabla w_i,\nabla w_j\rangle_g
       =\langle N_i,N_j\rangle\qquad\text{on }M.
\end{equation}
In particular, at any $p\in F_i\cap F_j$ we have
$\langle\nu_i,\nu_j\rangle_g(p)=\langle N_i,N_j\rangle$,
regardless of the codimension of the common face containing $p$.
This proves the equality of all the corresponding face angles. In particular, the combinotoral structure of $M$ and $P$ are the same via $f$.

We next show that the splitting given by $U$ is global.
Near any $p\in M$, complete $U$ to a local coordinate system $(U,z)$.
For each $F_i$ through $p$, the hypersurface $\{w_i=d_i\}$ contains
$F_i$ locally and has outer unit normal $\nu_i$ there. Applying
Lemma~\ref{lem:local-defining-functions} to these hypersurfaces, we
see that near $p$ the manifold is given by
\[
    \langle U,N_i\rangle\leq d_i\qquad(p\in F_i).
\]
Thus locally the range of $U$ is convex. The parallel fields
$\nabla u_k$ commute, their flows preserve the metric, and they
translate the $U$-coordinates. It follows that locally the metric is
a product, also at the boundary. Indeed, starting on a nearby
interior level set $U=a$, we lift the segment from $a$ to $y$ by
the flow of $\sum_k(y_k-a_k)\nabla u_k$ for time one. In a
sufficiently small coordinate neighborhood the above inequalities
keep the lift in $M$. The resulting coordinates give the product
metric in the interior and hence up to the boundary by continuity.

Define
\begin{equation}
    Q\coloneqq
    \bigcap_i\{y\in\R^m:\langle y,N_i\rangle\leq d_i\}.
\end{equation}
Any two points of $M$ can be joined by a minimizing curve for the
intrinsic distance. In the local product just
described, $U$ is affine along any such curve parametrized with
constant speed. It is therefore affine along the whole curve. Starting
the curve on $F_i$, we see that $w_i\leq d_i$ everywhere on $M$.
Consequently, $U(M)\subset Q$.
Since $U$ is a submersion in the interior and
$U(\partial M)\subset\partial Q$, the image $U(M^\circ)$ is a
nonempty open subset of $Q^\circ$. It is also closed in $Q^\circ$
by compactness of $M$. Thus $U(M^\circ)=Q^\circ$ and $U(M)=Q$.

Fix $a\in Q^\circ$ and let $L=U^{-1}(a)$. This is a compact manifold
without boundary. For $y\in Q^\circ$, the same flow as above carries
$L$ isometrically onto $U^{-1}(y)$. Indeed, the whole segment lies
in $Q^\circ$, so by compactness the flow exists up to time one,
and the reversed segment gives the inverse. Since the fields commute,
the differential of this parametrization in the $y_k$-direction is
$\nabla u_k$. We have thus obtained an isometry
$Q^\circ\times L\to M^\circ$. The interior of $M$ is connected, so
$L$ is connected. Taking metric completions gives an isometry
$Q\times L\to M$, since in the local products the Euclidean factors
are convex. Under this isometry $U$ is the projection onto $Q$.

The relative interiors of the facets of $Q$, multiplied by $L$, are
precisely the connected components of the smooth part of $\partial M$.
Taking closures gives $F_i=B_i\times L$, with outer normal $N_i$ on
$B_i$. Applying the same observation successively to the faces gives
all the faces of $M$ in the form $B\times L$.

Finally, let $B$ be a codimension-$k$ face of $Q$, $k\geq1$.
Since $B\times L$ has codimension $k$ in $M$,
Definition~\ref{def:polyhedralMap} gives a codimension-$k$ face
$G$ of $P$ such that
\[
    f(B\times L)\subseteq G\subseteq
    \bigcap_{B_i\supseteq B} f(F_i).
\]
The normal cone of $Q$ at $B$ is generated by the $N_i$ with
$B_i\supseteq B$. Each $N_i$ is also the outward unit normal of
$f(F_i)$, which contains $G$. Hence the normal cone of $Q$ at
$B$ is contained in the normal cone of $P$ at $G$. Both cones
have dimension $k$, so the relative interior of the first is an
open subset of the relative interior of the second.

The relative interiors of the cones in each normal fan partition
$\R^m$. Thus the relative interior of each normal cone of $P$ is
a disjoint union of relatively open sets, each the relative interior
of a normal cone of $Q$. By connectedness there is only one such
set. Taking closures, we see that the two normal fans agree.
The rays of a normal cone correspond precisely to the facets
containing the face. 
By polarity, the tangent cones at corresponding faces agree up
to translation. Since a convex Euclidean polyhedron agrees locally
with its tangent cone at each point, the local isometry follows.
\end{proof}

\begin{proof}[Proof of Theorem~\ref{thm:dihedralRigidity}]
For $n=1$, the manifold is an interval with its arc length coordinate.
For $n\geq2$, Lemmas~\ref{lemma:RicIITheta} and~\ref{lemma:dichotomy2} give $\operatorname{Ric}_g=0$, $\second_i=0$, equality of the dihedral angles and~\eqref{eq:angleSum}.
Since $\deg f\ne0$, we can apply Lemma~\ref{lem:polyhedral-splitting}
with $m=n$. The connected factor $L$ is a point. Thus $(M,g)$ is
isometric to a convex Euclidean polyhedron $Q$ locally isometric
to $(P,g_{eu})$. By~\eqref{eq:all-face-angles}, the face angles of
$(M,g)$ are equal to the corresponding face angles of $(P,g_{eu})$,
even if the two faces meet only in codimension three or higher.
Taking $f$ to be the identity map
gives Conjecture~\ref{conj:dihedral-rigidity}.
\end{proof}

\section{\texorpdfstring{$2$}{2}-systole inequality and rigidity}\label{sec:2systole}
In this section, we prove Theorem \ref{thm:2systole}.
\subsection{A weighted \texorpdfstring{$2$}{2}-systole inequality}
We begin with a $2$-systole inequality for weighted scalar curvature and weighted mean curvature.

\begin{theorem}\label{thm:2sys-ball}
	Let $B^{n-2}$ be the Euclidean ball and $M^n$, $n\geq3$, be a compact connected oriented manifold with smooth boundary. Let $g$ be a Riemannian metric on $M$ and $F\colon \partial M\to \partial B^{n-2}=\sph^{n-3}$ a smooth map with $[F^{-1}(p)]\ne0$ in $H_2(M;\mathbb Q)$ for some regular value $p$, as for $M^n=\sph^2\times B^{n-2}$ with $F$ the projection map to the second component. Fix $\mu>\frac{n-1}{n}$ and $\sigma>0$. Suppose that there exist $\delta>0$ and $f\in C^\infty(M)$ such that
	\begin{itemize}
		\item $\Sc_{\mu,f}(g)\coloneqq \Sc(g)-2\Delta f-\mu |df|^2\geq \sigma+\delta$, and
		\item $H(g)+\nu(f)-\|dF\|_\tr\geq\delta$, where $\nu$ is the unit outer normal vector of $\partial M$.
	\end{itemize}
	Then there is a smooth embedded $2$-sphere $\Sigma\subset M^\circ$ with $[\Sigma]\ne0$ in $H_2(M;\mathbb Q)$ and area $<8\pi/\sigma$. In particular, $\sys_2(M,g)<\frac{8\pi}{\sigma}$.	
\end{theorem}

We adapt the capillary reduction of \cite[Section~4]{WWXZ26}, keeping
the lower bound $\sigma$ fixed. We need to introduce a non-compact version of Theorem \ref{thm:2sys-ball} for dimension reduction.

\begin{proposition}\label{prop:reduction}
	Let $(M^n,g)$ be a complete oriented Riemannian manifold with smooth, possibly non-compact boundary for $n\geq 3$. Let $F\colon \partial M\to \partial B^{n-2}=\sph^{n-3}$ be a smooth map. Let $\sigma>0$ be a positive number. Assume that the following hold.
	\begin{enumerate}
		\item For the preimages $B_\pm\coloneqq F^{-1}(p_\pm)$ of the two poles of $\sph^{n-3}$, $\partial M\setminus B_+$ is precompact.
		\item There exists a regular value $p_0\in \sph^{n-3}$, $p_0\ne p_+$, such that $F^{-1}(p_0)$ is a two-dimensional closed surface, possibly disconnected, and $[F^{-1}(p_0)]\ne 0$ in $H_2(M;\mathbb Q)$.
		\item There exist $f\in C^\infty(M)$, $\mu>\frac{n-1}{n}$ and $\delta>0$ such that
		\begin{itemize}
			\item $\Sc_{\mu,f}(g)\coloneqq \Sc(g)-2\Delta f-\mu|df|^2\geq \sigma+\delta$, and
			\item $H(g)+\nu(f)-\|dF\|_\tr\geq\delta$, where $\nu$ is the unit outer normal vector of $\partial M$.
		\end{itemize}
	\end{enumerate}
	Then $\sys_2(M,g)\leq\operatorname{Area}_g(\Sigma)< \frac{8\pi}{\sigma}$ for some smooth embedded $2$-sphere $\Sigma\subset M^\circ$ with $[\Sigma]\ne0$ in $H_2(M;\mathbb Q)$.
\end{proposition}

We now sketch the dimension reduction of Proposition \ref{prop:reduction}. We assume that $n\geq 4$, while $n=3$ is treated separately at the last step. We only give the details of the first reduction step, while the remaining steps follow by induction.

\subsubsection*{Step 1. Construct a capillary hypersurface}
	Put $m=n-1$ and $\rho=e^f$. As in \cite[Lemma~3.1]{WWXZ26}, collapse small polar caps with boundaries transverse to $F$, fixing a regular fiber away from the poles (cf.~\emph{Step 5}), so each component of $B_\pm$ has nonempty interior, decreasing $\delta$ if necessary. For $n\geq4$, let $\psi\colon \sph^{n-3}\to [0,\pi]$ be the spherical
	distance from $p_-$ and set $\mu_\partial=\cos(\psi\circ F)$.
	Take the barrier $\Psi\leq0$ of \cite[Lemma~4.2]{WWXZ26}, finite on a
	relatively compact open set $U$, zero near $\overline{\partial M\setminus B_+}$, with vanishing boundary normal derivative, and satisfying on $U$
	\[
	\delta_0\Psi^2-|\nabla\Psi|+\delta/4\geq0,\qquad
	\delta_0=\frac{(m+1)\mu-m}{2(m\mu-m+1)}>0 .
	\]
	If $M$ is compact, simply take $U=M$ and $\Psi=0$. Among finite-perimeter sets
	$\Omega\subset U$ containing $B_-$, minimize
\begin{equation}\label{eq:A}
		\mathcal A(\Omega)=
	\int_{\partial^*\Omega\cap M^\circ}\rho\,dA
	-\int_\Omega \rho\Psi\,dV-\int_{\Omega\cap\partial M}\rho\mu_\partial\,dA,
\end{equation}
	where $\Omega\cap\partial M$ denotes the set where $\Omega$ has trace one. The maximum principle and
	the strict boundary barriers give a minimizer containing a neighborhood
	of $B_-$ and avoiding a neighborhood of $B_+$, with $\overline\Omega\subset U$. Its hypersurface
	$Y=\overline{\partial^*\Omega\cap M^\circ}$ is compact. The singular
	set $S$ of $Y$ is empty for $m\leq3$ and has Hausdorff dimension at most $m-4$
	for $m\geq 4$ \cite[Lemmas~4.3--4.4]{WWXZ26}. Furthermore, the Assouad dimension of the singular set is also at most $m-4$ \cite[Section 5]{WWXZ26}. Here we recall that we say $S$ has Assouad dimension at most $q$ if for any $\varepsilon>0$, any $0<r<R$, any $x\in S$, and any $r$-separated subset $\mathcal N_r$ of $S$,
	$$\#(B^Y_R(x)\cap \mathcal N_r)\leq C_\varepsilon\cdot \Big(\frac{R}{r}\Big)^{q+\varepsilon}$$ 
	for some $C_\varepsilon>0$ independent of $x,r,R,\mathcal N_r$.
	
	Write $Y_{\rm reg}=Y\setminus S$, let $\nu_Y$ be the unit normal of $Y_{\rm reg}$ pointing out of $\Omega$,
	and let $\mathbf n$ be the unit outward normal vector of $\Omega\cap\partial M$ in $\partial M$.
	For a variation field $X$ tangent to $\partial M$ and supported away
	from $S$, the first variation is
	\[
	\int_{Y_{\rm reg}}\rho\,(H_Y+\nu_Y(f)-\Psi)\langle X,\nu_Y\rangle\,dA
	+\int_{\partial Y_{\rm reg}}\rho\,(\cos J-\mu_\partial)
	\langle X,\mathbf n\rangle\,ds ,
	\]
	where $\cos J=-\langle\nu_Y,\nu\rangle$. Thus $H_Y+\nu_Y(f)=\Psi$ on
	$Y_{\rm reg}$ and $J=\psi\circ F$ along the regular contact boundary.
	For $\varphi\in C^\infty_c(Y_{\rm reg})$, smooth up to the regular
	boundary, the second variation gives
	\begin{multline*}
		0\leq \int_{Y_{\rm reg}}\rho\bigl\{|\nabla^Y\varphi|^2-
		[\operatorname{Ric}_g(\nu_Y,\nu_Y)+|\second_Y|^2
		-\operatorname{Hess}(f)(\nu_Y,\nu_Y)+\nu_Y(\Psi)]\varphi^2\bigr\}\,dA\\
		+\int_{\partial Y_{\rm reg}}\rho\left[
		H_{\partial Y}-\frac{H_{\partial M}}{\sin J}
		-H_Y\cot J+\frac{\mathbf n(\psi\circ F)}{\sin J}
		\right]\varphi^2\,ds .
	\end{multline*}
	Here $H_{\partial Y}$ is taken in $Y$ with the outward normal
	$\nu_{\partial Y}$. 
	
	For $n\geq4$, let $P\colon \sph^{n-3}\setminus\{p_\pm\}\to\sph^{n-4}$ be the projection onto the equator,
	and set $\hat F=P\circ F|_{Y\cap\partial M}$. Since $Y$ misses
	$B_\pm$, $\hat F$ is Lipschitz. The Gauss equation,
	$|\second_Y|^2\geq H_Y^2/m$ and the barrier inequality give the interior
	estimate of \cite[(4.9)--(4.11)]{WWXZ26}, with the term $-\sigma/2$
	retained from $-\Sc_{\mu,f}(g)/2$. On the boundary, polar coordinates
	give $\mathbf n(\psi\circ F)+\sin J\,\|d\hat F\|_{\tr}
	\leq\|dF\|_{\tr}$ \cite[Lemma~4.5]{WWXZ26}, and $\Psi\cos J\geq0$.
	Consequently the induced metric $g_Y$ satisfies
	\begin{multline}\label{eq:sys-spec}
		0\leq\int_{Y_{\rm reg}}\rho\left[|\nabla^Y\varphi|^2+
		\left(\frac{\Sc_{\mu,f|_Y}(g_Y)-\sigma}{2}
		-\frac{\delta}{4}\right)\varphi^2\right]\,dA\\
		+\int_{\partial Y_{\rm reg}}\rho\left[
		H_{\partial Y}+\nu_{\partial Y}(f)-\|d\hat F\|_{\tr,g_Y}
		-\delta\right]\varphi^2\,ds .
	\end{multline}

	\subsubsection*{Step 2. Conformally blow up the singularity}
	This step is only necessary for $m\geq 4$, while the singular set is empty for $m=3$.
	
	For $m\geq4$, decreasing $\mu>m/(m+1)$ as in \cite[(4.21)]{WWXZ26}
	ensures 
	$$B=\frac49[(m-2)(m-3)+3-\mu(m-2)^2]\geq0$$ and preserves
	\eqref{eq:sys-spec}. Take $W=1$, $\hat g=g_Y$, $\hat f=f|_Y$ if $S=\varnothing$. Otherwise put
	$r=d_Y(\cdot,S)$ for the intrinsic distance ($r^{-1}=0$ on components disjoint from $S$) and set
	\[
	\mathcal Lu=-\Delta^Yu+(m-2)(\mu-1)\langle\nabla^Y f,\nabla^Yu\rangle .
	\]
	We solve a Neumann equation in \cite[Lemma 4.10]{WWXZ26} with $k=4$, $\varepsilon=1/2$ using the Green function to obtain a smooth nonnegative function $u$ on $Y_{\rm reg}$, such that near $S$,
	\[
	u\asymp r^{-3/2},\qquad
	\frac{\mathcal Lu}{u}\geq c r^{-2},\qquad
	\frac{\nu_{\partial Y}u}{u}\geq c r^{-1}\quad\text{on }\partial Y_{\rm reg}.
	\]
	
	The above estimates result from estimating the Green function of $\mathcal L+1$ in \cite[Lemma 4.9]{WWXZ26}. This follows from the Assouad dimension bound \cite[Section 5]{WWXZ26}.
	
	Set $W=1+\eta\chi u$, where $0\leq\chi\leq1$ is smooth, equal to one near $S$ and
	supported in a small neighborhood of $S$. For $\eta>0$ put
	\[
	\hat g=W^{4/3}g_Y,\qquad
	\hat f=f|_Y-\frac23(m-2)\log W,~\hat \rho=e^{\hat f}.
	\]
	This metric is complete. The conformal
	identities on the regular part are
	\begin{gather*}
		W^{4/3}\Sc_{\mu,\hat f}(\hat g)
		=\Sc_{\mu,f|_Y}(g_Y)+\frac{4\mathcal LW}{3W}
		+B|\nabla^Y\log W|^2,\\
		W^{2/3}\bigl(H_{\partial Y}(\hat g)+\hat\nu(\hat f)\bigr)
		=H_{\partial Y}(g_Y)+\nu_{\partial Y}(f)
		+\frac23\nu_{\partial Y}(\log W).
	\end{gather*}
	Here $\hat\nu=W^{-2/3}\nu_{\partial Y}$. With respect to the conformal metric, the trace
	norm also scales by $W^{-2/3}$. Therefore, we obtain as in \cite[Lemma 4.8]{WWXZ26}
	\begin{equation}\label{eq:conformalW}
	\begin{split}
		0\leq&~ \int_{Y_{\rm reg}}\hat \rho\Big(|\nabla^{\hat g}\varphi|^2_{\hat g}+\frac 1 2\Sc_{\mu,\hat f}(\hat g)\varphi^2-W^{-4/3}\big(\frac\sigma 2+\frac\delta 4+\frac{2\mathcal LW}{3W}\big)\varphi^2\Big)d\mathcal H^m_{\hat g}\\
		&~+\int_{\partial Y_{\rm reg}}\hat\rho\Big(H_{\partial Y}(\hat g)-\|d\hat F\|_{\tr,\hat g}+\hat\nu(\hat f)-\delta W^{-2/3}\Big)\varphi^2d\mathcal H^{m-1}_{\hat g}\\
		&~-\frac 2 3\int_{\partial Y_{\rm reg}}\hat\rho W^{-2/3}\frac{\nu_{\partial Y}(W)}{W}\varphi^2d\mathcal H^{m-1}_{\hat g}
	\end{split}
	\end{equation}
	
	We claim that for sufficiently small $\eta>0$, we have
	\begin{equation}\label{eq:boundedBelowBySigma}
		W^{-4/3}\left(\frac{\sigma}{2}+\frac{\delta}{4}
		+\frac{2\mathcal LW}{3W}\right)\geq \frac{\sigma}{2}+\frac\delta 8.
	\end{equation}
	In fact, we recall that $W=1+\eta\chi u$:
	\begin{itemize}
		\item Outside the support of $\chi$, the above inequality clearly holds as $W\equiv 1$.
		\item Near $S$ when $r$ is small, we have $\chi=1$, $u\asymp r^{-3/2}$, and $\frac{\mathcal Lu}{u}\geq cr^{-2}$. Therefore, 
		$$W^{4/3}-1\leq\frac43 W^{1/3}\eta u\leq C(r^2+\eta^{4/3})\frac{\mathcal LW}{W}\leq\frac{2}{3(\sigma/2+\delta/8)}\frac{\mathcal LW}{W}\quad\text{for small }r,\eta.$$
		\item In between, since $r$ is bounded from below, $u$ and $\mathcal L(\chi u)$ are uniformly bounded. Therefore, one can find $\eta>0$ sufficiently small so that \eqref{eq:boundedBelowBySigma} holds.
	\end{itemize}
	The boundary estimate follows from the same argument as in \cite[Lemma 4.11]{WWXZ26}:
	$$\delta W^{-2/3}+\frac 2 3W^{-2/3}\frac{\nu_{\partial Y}(W)}{W}\geq \frac\delta 2+\frac{\delta'W^{-2/3}}{r}$$
	for some $\delta'>0$, when $\eta>0$ is sufficiently small.
	Therefore, \eqref{eq:conformalW} gives
		\begin{equation}\label{eq:conformalW2}
		\begin{split}
			0\leq&~ \int_{Y_{\rm reg}}\hat \rho\Big(|\nabla^{\hat g}\varphi|^2_{\hat g}+\frac 1 2\big(\Sc_{\mu,\hat f}(\hat g)-\sigma-\frac{\delta}{4}\big)\varphi^2\Big)d\mathcal H^m_{\hat g}\\
			&~+\int_{\partial Y_{\rm reg}}\hat\rho\Big(H_{\partial Y}(\hat g)-\|d\hat F\|_{\tr,\hat g}+\hat\nu(\hat f)-\frac \delta2-\delta' W^{-2/3}r^{-1}\Big)\varphi^2d\mathcal H^{m-1}_{\hat g}
		\end{split}
	\end{equation}
 For $S=\varnothing$, this step is not needed (omit the $\delta'$ term). Hence when $m\leq 3$, the resulting $Y$ is always compact. We emphasize that by construction, $\hat g=W^{4/3}g_Y$, and the conformal factor $W$ is always at least one.
	
\subsubsection*{Step 3. Modify the map}
If $S=\varnothing$, take $\widetilde F=\hat F$. Otherwise, using the extra $(\delta'W^{-2/3}r^{-1})$-term in \eqref{eq:conformalW2}, we can modify the map $\hat F$ to a new map $\widetilde F$ via a homotopy, so that 
	\[
\|d\widetilde F\|_{\tr,\hat g}\leq
\|d\hat F\|_{\tr,\hat g}
+\frac12\delta' W^{-2/3}r^{-1},
\]
and $\widetilde F$ maps the boundary of the complete manifold $(Y_{\rm reg},\hat g)$ to the north pole of $\sph^{m-3}$ outside a compact set, as in \cite[Lemma 4.12]{WWXZ26}, satisfying item (1) of Proposition \ref{prop:reduction} for dimension $m=n-1$. The choice of the poles of $\sph^{m-3}$ is flexible, and we will fix this choice in \emph{Step 5}.

\subsubsection*{Step 4. Deduce the pointwise inequality from the spectral inequality}
	
	Choose $\varepsilon>0$ small enough and $h$ smooth with $0\leq h-\|d\widetilde F\|_{\tr,\hat g}\leq\varepsilon$. Applying the compact exhaustion argument in \cite[Lemma~4.14]{WWXZ26} with the extra term $-\sigma/2$, we construct a positive solution $v>0$ on each component of $Y_{\rm reg}$ satisfying, in the metric $\hat g$,
	\begin{gather*}
		-\Delta v-\langle\nabla\hat f,\nabla v\rangle
		+\frac12(\Sc_{\mu,\hat f}(\hat g)-\sigma-\varepsilon)v=\lambda v,
		\qquad \lambda\geq0\text{ locally constant},\\
		\hat\nu(v)+(H_{\partial Y}(\hat g)+\hat\nu(\hat f)-h-\varepsilon)v=0 .
	\end{gather*}
	Set $\widetilde f=\hat f+\log v$
	and choose $(m-1)/m<\widetilde\mu<2-1/\mu$. By direct computation and completing the square as in \cite[Lemma 4.14]{WWXZ26}, we obtain on $(Y_{\rm reg},\hat g)$:
	\begin{gather*}
		\Sc_{\widetilde\mu,\widetilde f}(\hat g)
		\geq \sigma+\varepsilon+2\lambda,\qquad
		H_{\partial Y}(\hat g)+\hat\nu(\widetilde f)
		-\|d\widetilde F\|_{\tr,\hat g}\geq\varepsilon .
	\end{gather*}
	This gives item (3) in Proposition \ref{prop:reduction} in dimension $m$, with the same $\sigma$.
	
\subsubsection*{Step 5. Fix the topology.}

Now we verify that
\begin{itemize}
	\item the topological obstruction, item (2) of Proposition \ref{prop:reduction}, is preserved after the dimension reduction, and
	\item the area does not decrease under the conformal change.
\end{itemize} 

By item~(2), for some regular value $p_0\ne p_+$ in $\sph^{n-3}$, the whole preimage $F^{-1}(p_0)$ is a closed two-dimensional surface and $[F^{-1}(p_0)]\ne 0$ in $H_2(M;\mathbb Q)$ under
inclusion. We now assume that $n\geq 4$, while $n=3$ will be treated separately later. When $n\geq 4$, the class $[F^{-1}(p)]\in H_2(M;\mathbb Q)$ is the same for any regular value $p\ne p_+$ in $\sph^{n-3}$, as any two such points can be joined by an embedded arc in $\sph^{n-3}\setminus\{p_+\}$ transverse to $F$. 

Let $\Omega$ be the minimizer obtained in \emph{Step 1}. We pick a common regular value $q\in \sph^{n-4}\subset\sph^{n-3}$ of $P\circ F\colon \partial M\setminus(B_-\cup B_+)\to \sph^{n-4}$ and $\hat F|_{\partial Y_{\rm reg}}$ such that $q\notin \hat F(S\cap \partial M)$. Such a choice is possible by Sard's theorem and the fact that $\hat F$ is Lipschitz and $\dim_{\mathcal H} S\leq m-4<n-4$ for $m\geq4$. For $n=4$, $S$ is empty and either point of $\sph^0$ can
serve as $q$. Use $q$ as the new south pole in \emph{Step 3}.

Let $\gamma:[0,\pi]\to\sph^{n-3}$ be the spherical geodesic through $q$, from
$p_-$ to $p_+$. By Sard's theorem applied to $\psi\circ F$ on $(P\circ F)^{-1}(q)$, we take $a\in (0,\pi)$ arbitrarily small with $y=\gamma(a)$ a regular value of $F$. For small $a>0$, the whole
fiber $F^{-1}(y)$ lies in $\Omega\cap \partial M$ below $Y$. Since $q$ is a common regular value outside $\hat F(S\cap\partial M)$, 
$$\overline\Omega\cap \partial M\cap F^{-1}(\gamma([a,\pi)))$$
is a compact oriented three-manifold with boundary. Its boundary at $a$ is $F^{-1}(y)$, and its boundary on the other side is exactly $\hat F^{-1}(q)$. Therefore, we obtain that
\[
[\hat F^{-1}(q)]=\pm[F^{-1}(y)]\ne0
\qquad\text{in }H_2(M;\mathbb Q).
\]
In particular, 
$$[\hat F^{-1}(q)]\ne 0
\qquad\text{in }H_2(Y_{\rm reg};\mathbb Q).$$
We emphasize that by construction, retaining all components throughout the dimension reduction, the generic preimages in item (2) all represent the same class in $H_2(M;\mathbb Q)$, up to $\pm 1$.

In \emph{Step 3}, the map is modified from $\hat F$ to $\widetilde F\colon \partial Y_{\rm reg}\to\sph^{m-3}$. The homotopy takes place only near $S$ and avoids $q$ there. Thus $\hat F^{-1}(q)=\widetilde F^{-1}(q)$ and $[\widetilde F^{-1}(q)]\ne0$ in $H_2(Y_{\rm reg};\mathbb Q)$.

Finally, we need to compare the area. We recall that throughout the previous four steps, the only place that the metric is changed is the conformal change in \emph{Step 2}, on $Y_{\rm reg}$ from the restricted metric $g_Y$ to the conformal metric $\hat g=W^{4/3}g_Y$. By construction, $W\geq 1$. Therefore, if there is a closed surface $\Sigma\subset Y_{\rm reg}$ such that $[\Sigma]\ne 0$ in $H_2(M;\mathbb Q)$, then
$$\operatorname{Area}_{g_Y}(\Sigma)
\leq \operatorname{Area}_{\hat g}(\Sigma).$$
	
\subsubsection*{Step 6. The last two-dimensional case}
We repeat the construction and the arguments in \emph{Steps 1--5} until the ambient dimension equals three. At this step, we obtain a manifold $(Y^3,g_3)$ with boundary, and a map $F_3\colon \partial Y\to \sph^0=\{p_-,p_+\}$, such that $[F_3^{-1}(p_-)]\ne 0$ in $H_2(Y;\mathbb Q)$. In fact, as argued in \emph{Step 5}, $[F_3^{-1}(p_-)]\ne 0$ in $H_2(M;\mathbb Q)$. For $n\geq4$, $Y$ is compact and consequently $F_3^{-1}(p_\pm)$ are both non-empty. For $n=3$, take $(Y,g_3,F_3)=(M,g,F)$. The curvature conditions hold by induction:
	\begin{itemize}
	\item $\Sc_{\mu_3,f_3}(g_3)\coloneqq \Sc(g_3)-2\Delta f_3-\mu_3 |df_3|^2\geq \sigma+\delta_3$ for some $\delta_3>0$ and $\mu_3>2/3$, and
	\item $H(g_3)+\nu(f_3)-\|dF_3\|_\tr\geq\delta_3$, where $\nu$ is the unit outer normal vector of $\partial Y$.
\end{itemize}

We now apply the same construction as in \emph{Step 1} for all $\Omega\subset U\subset Y$ that contain $F_3^{-1}(p_-)$ and stay away from $F_3^{-1}(p_+)$ for the functional in \eqref{eq:A} with $\mu_\partial=\mp1$ on $F_3^{-1}(p_\pm)$. The resulting bubble $\Sigma^2\subset Y^\circ$ is a smooth closed oriented surface, possibly disconnected, with $[\Sigma]=\pm[F_3^{-1}(p_-)]\in H_2(Y;\mathbb Q)$. Furthermore, the same variation formulas in \emph{Step 1}, namely \eqref{eq:sys-spec} without the boundary term, give
	\begin{equation}
\begin{split}
		0\leq&~\int_{\Sigma}\rho\left[|\nabla^\Sigma\varphi|^2+
	\left(\frac{\Sc_{\mu_3,f_3|_\Sigma}(g_3|_\Sigma)-\sigma}{2}
	-\frac{\delta_3}{4}\right)\varphi^2\right]\,dA\\
	=&~\int_{\Sigma}\rho\left[|\nabla^\Sigma\varphi|^2+
	\frac 1 2\left(\Sc(g_3|_\Sigma)-2\Delta^\Sigma(f_3)-\mu_3|\nabla^\Sigma f_3|^2-\sigma
	-\frac{\delta_3}{2}\right)\varphi^2\right]\,dA
\end{split}
\end{equation}
with $\rho=e^{f_3}$. 

Though $\Sigma$ may be disconnected, there is at least one of its components whose fundamental class is non-zero in $H_2(M;\mathbb Q)$. So we may assume that $\Sigma$ is connected.
	Taking $\varphi=e^{-f_3/2}$, we obtain
	\[
	\left(\frac{\sigma}{2}+\frac{\delta_3}{4}\right)
	\operatorname{Area}_{g_3}(\Sigma)
	+\left(\frac{\mu_3}{2}-\frac14\right)
	\int_\Sigma|\nabla^\Sigma f_3|^2\,dA
	\leq \int_\Sigma K\,dA=2\pi\chi(\Sigma).
	\]
	Here $\int_\Sigma\Delta^\Sigma f_3\,dA=0$ by closedness, and the final
	equality is Gauss--Bonnet. Since $\mu_3>2/3$, the right-hand side is
	positive. Thus $\Sigma$ is a sphere with $\chi(\Sigma)=2$. Consequently, its area is less than $8\pi/\sigma$. By the monotonicity in \emph{Step~5}, since $[\Sigma]\ne 0$ in $H_2(M;\mathbb Q)$, we conclude that the $2$-systole of $(M,g)$ is less than $8\pi/\sigma$. This finishes the proof of Proposition \ref{prop:reduction}, hence Theorem \ref{thm:2sys-ball}.

\subsection{\texorpdfstring{$2$}{2}-systole inequality and rigidity}
In this subsection, we finish the proof of Theorem \ref{thm:2systole}.

As in Proposition \ref{prop:spectralDihedral}, we first prove a spectral version of Theorem \ref{thm:2systole}. Let $(M^n,g)$ be a compact polyhedral manifold as in Theorem \ref{thm:2systole}. We use the following energy functional
	\begin{equation}
	Q_{g}(u)=2\int_M |\nabla u|^2 +\int_M\Sc(g)u^2
	+2\sum_{i}\int_{F_i} H_g(F_i)u^2.
\end{equation}
Denote by $\lambda_g$ its bottom energy
\begin{equation}
	\lambda_g=\inf_{u\in H^1(M),u\ne 0}\frac{Q_g(u)}{\|u\|^2_{L^2(M)}}.
\end{equation}
We emphasize that the coefficient here is different from that in \eqref{eq:energy}. Previously, the energy functional in \eqref{eq:energy} comes from the conformal change formula. However, here we cannot apply a conformal change as in the proof of Proposition \ref{prop:spectralDihedral}, since it need not preserve the scalar curvature lower bound. Instead, we use weighted scalar curvature without changing the metric.

We prove the following spectral version of Theorem \ref{thm:2systole}.
\begin{proposition}\label{prop:spectralSystole}
	Let $(M^n,g)$ be a compact connected oriented polyhedral manifold with $n\geq 3$, and $P^{n-2}$ a Euclidean convex polyhedron in $\R^{n-2}$. Let $f\colon M\to P$ be a polyhedral map such that $[f^{-1}(p)]\ne 0$ in $H_2(M;\mathbb Q)$ for a generic point $p\in P$. Assume that
	$$\theta_{ij}(g)\leq \overbar\theta_{ij}\textup{ for any codimension two face }F_{ij}\textup{ of }M.$$
	 If $\lambda_g>\sigma>0$, then there is a smooth embedded two-sphere $\Sigma\subset M^\circ$ with $[\Sigma]\ne0$ in $H_2(M;\mathbb Q)$ and area $< 8\pi\sigma^{-1}$. In particular, $\sys_2(M,g)<8\pi\sigma^{-1}$.
\end{proposition}
\begin{proof}
	From the map $f$, for any codimension one face $F_i$ of $M$, the map $N_i\colon F_i\to \sph^{n-3}$ is defined as the pull-back of the constant outer normal vector of the corresponding face of $P$. In particular, $dN_i=0$. As in the proof of Proposition \ref{prop:spectralDihedral}, we use the smooth representative of $f$ in Lemma \ref{lem:smooth-polyhedral-map} and take $N=(f-p_0)/|f-p_0|$ near $\partial M$ for an interior regular value $p_0$. Here the oriented fiber class is Poincar\'e dual to the pullback of the relative orientation class of $P$. By Proposition \ref{prop:smoothing}, we obtain a compact manifold with smooth boundary $(M_\varepsilon,g_\varepsilon)$ and $f_\varepsilon\colon \partial M_\varepsilon\to \sph^{n-3}$. In particular, $[f_\varepsilon^{-1}(q)]=\pm[f^{-1}(p_0)]\ne 0$ in $H_2(M;\mathbb Q)$ for a generic point $q\in \sph^{n-3}$. Indeed, the preimage in $M_\varepsilon$ of the ray from $p_0$ in a generic direction gives a cobordism between the interior fiber and the boundary fiber of $N$, and $f_\varepsilon$ is homotopic to $N|_{\partial M_\varepsilon}$.
	
	By item (4) of Proposition \ref{prop:smoothing} and the same argument as in the proof of Proposition \ref{prop:spectralDihedral}, if we define
	\begin{equation}
		Q_{g_\varepsilon}(v)=2\int_{M_\varepsilon} |\nabla v|^2 +\int_{M_\varepsilon} \Sc(g_\varepsilon)v^2 
		+2\int_{\partial M_\varepsilon} (H(g_\varepsilon)-\|df_\varepsilon\|_\tr)v^2,
	\end{equation}
	then its bottom energy
	\begin{equation}
		\lambda_{g_\varepsilon}\coloneqq \inf_{v\in H^1(M_\varepsilon),v\ne 0}\frac{Q_{g_\varepsilon}(v)}{\|v\|^2_{L^2(M_\varepsilon)}}
	\end{equation}
	satisfies $\lambda_{g_\varepsilon}>\sigma$, provided that $\varepsilon>0$ is sufficiently small.

	The remaining argument applies to any smooth $F$ homotopic to $f_\varepsilon$ with $\lambda_{\varepsilon,F}>\sigma$ for $A=2$. Replacing $\|dF\|_\tr$ by a sufficiently close smooth function $h>\|dF\|_\tr$, we can choose $\delta>0$ small enough that the following eigenvalue problem has a positive first eigenvalue $\alpha$ with eigenfunction $v>0$.
	\begin{equation}
		\begin{cases}
			\displaystyle-2\Delta v+(\Sc(g_\varepsilon)-\sigma-\delta) v=\alpha v,\\
			\displaystyle\frac{\partial v}{\partial \nu}=-\big(H(g_\varepsilon)-h-\delta\big)v,
		\end{cases}
	\end{equation}
	where $\nu$ denotes the unit outer normal vector field of $\partial M_\varepsilon$. Therefore, on $(M_\varepsilon,g_\varepsilon)$ with weight $\log v$, we have
	\begin{itemize}
		\item $\Sc_{1,\log v}(g_\varepsilon)=\sigma+\delta+\alpha+|\nabla\log v|^2>\sigma+\delta$, and
		\item $H(g_\varepsilon)+\nu(\log v)-\|dF\|_{\tr}\geq\delta>0.$
	\end{itemize}
	By Theorem \ref{thm:2sys-ball}, we obtain a sphere in $M_\varepsilon$ with nonzero homology class and area $<8\pi\sigma^{-1}$. By Proposition \ref{prop:smoothing}, the inclusion $M_\varepsilon\subset M$ is a homotopy equivalence. This finishes the proof.
\end{proof}

Comparing Proposition \ref{prop:spectralSystole} and Theorem \ref{thm:2systole}, it suffices to show the rigidity.

\begin{proof}[Proof of Theorem \ref{thm:2systole}]
	If $n=2$, then $M$ is a closed oriented surface of Gauss curvature at least $\sigma/2$. By Gauss--Bonnet, $M$ is a sphere of area at most $8\pi/\sigma$, with equality only for constant curvature. Both systoles equal its area by the degree formula. Suppose now that $n\geq3$.
	From the map $f$, for any codimension one face $F_i$ of $M$, the map $N_i\colon F_i\to \sph^{n-3}$ is defined as the pull-back of the constant outer normal vector of the corresponding face of $P$.
	We recall the energy functional
	\begin{equation}
		Q_{g}(u)=2\int_M |\nabla u|^2 +\int_M\Sc(g)u^2
		+2\sum_{i}\int_{F_i} H_g(F_i)u^2,
	\end{equation}
	and its bottom energy
	\begin{equation}
		\lambda_g=\inf_{u\in H^1(M),u\ne 0}\frac{Q_g(u)}{\|u\|^2_{L^2(M)}}.
	\end{equation}
	By assumption, we have $\lambda_g\geq\sigma>0$. Applying Proposition \ref{prop:spectralSystole} with $0<\sigma'<\sigma$ and letting $\sigma'\to\sigma$, we have $\sys_2(M,g)\leq 8\pi\sigma^{-1}$.
	
	Now we prove the rigidity. Assume that $\sys_2(M,g)=8\pi\sigma^{-1}$ for either systole. If the bottom spectrum $\lambda_g$ is strictly greater than $\sigma$, then by Proposition \ref{prop:spectralSystole}, we have	$\sys_2(M,g)<8\pi\sigma^{-1}$, which is a contradiction. Therefore $\lambda_g=\sigma$. Applying the energy identity to a first eigenfunction, we see that it is constant and that
	\begin{equation}
		\Sc(g)\equiv \sigma,\textup{ and }H(g)\equiv 0.
	\end{equation}
	
	The following argument is similar to the proof of the rigidity part of Theorem \ref{thm:dihedralRigidity}. We first consider a variation $g_t=g+tk$. By Lemma \ref{lemma:variation1}, at $t=0$ we have
	\begin{align*}
		\operatorname{vol}_g(M)\frac{d\lambda_{g_t}}{dt}=&~
		-\int_M\langle \operatorname{Ric}_g,k\rangle d\mathcal H^{n}_g-\sum_{i}\int_{F_i}\langle \second_i,k^{F_i}\rangle d\mathcal H^{n-1}_g\\
		&-\sum_{i<j}\int_{F_{ij}}\frac{(k(\nu_i,\nu_i)+k(\nu_j,\nu_j))\cos\theta_{ij}(g)+2k(\nu_i,\nu_j)}{\sin\theta_{ij}(g)}d\mathcal H^{n-2}_g.
	\end{align*}
	We have the following observation.
	\begin{itemize}
		\item 		If $\operatorname{Ric}_g$ is negative in some direction in the interior of $M$, then we choose $k\geq 0$ supported nearby with $\int_M\langle\operatorname{Ric}_g,k\rangle<0$. It follows that for small positive $t$, $\lambda_{g_t}>\lambda_g=\sigma$ and also $g_t\geq g$. By Proposition \ref{prop:spectralSystole}, we have 
		$$\sys_2(M,g)\leq \sys_2(M,g_t)<8\pi\sigma^{-1}.$$
		This leads to a contradiction. Therefore, we obtain that $$\operatorname{Ric}_g\geq 0.$$
		\item Similarly, if $\second_i$ is negative in some direction in the interior of some face $F_i$, then we choose $k\geq 0$ with $\int_{F_i}\langle \second_i,k^{F_i}\rangle<0$, supported in a sufficiently thin collar of this patch. It follows that for small positive $t$, $\lambda_{g_t}>\lambda_g=\sigma$ and also $g_t\geq g$. By Proposition \ref{prop:spectralSystole}, this leads to a contradiction. Therefore, we obtain that $\second_i\geq 0$. Since $H(g)\equiv 0$, we have
		\begin{equation}
			\second_i\equiv 0.
		\end{equation}
		\item Suppose that $\theta_{ij}(g)<\overbar\theta_{ij}$ in the interior of some codimension two face $F_{ij}$. We choose a symmetric bilinear form here such that $k^0(\nu_i,\nu_i)=k^0(\nu_j,\nu_j)=1$ and $k^0(\nu_i,\nu_j)=-b$, where $\sup|\cos\theta_{ij}(g)|<b<1$.  Therefore $k^0$ is positive definite on the normal plane, and
		$$(k^0(\nu_i,\nu_i)+k^0(\nu_j,\nu_j))\cos\theta_{ij}(g)+2k^0(\nu_i,\nu_j)=2(\cos\theta_{ij}(g)-b)<0.$$
		Multiply $k^0$ by a nonzero nonnegative cutoff supported in this patch and extend it to a nonnegative tensor $k$ supported in a sufficiently thin neighborhood, so that the interior term is arbitrarily small. Then the variation $g+tk$ for small positive $t$ satisfies $\lambda_{g_t}>\lambda_g=\sigma$ and $g_t\geq g$. Also, the dihedral angle comparison is still guaranteed. By Proposition \ref{prop:spectralSystole}, this leads to a contradiction. Therefore, we obtain that $$\theta_{ij}(g)=\overbar\theta_{ij}\textup{ at all codimension two faces.}$$
	\end{itemize}
	
	Now we deform the vector fields $N_i$ as in Lemma \ref{lemma:dichotomy2}. Note that this deformation does not change systole, so we only need to estimate the bottom energy. By the proof of Proposition \ref{prop:spectralSystole}, $\lambda_{\varepsilon,f_{\varepsilon,t}}\leq\sigma$ since $f_{\varepsilon,t}$ is homotopic to $f_\varepsilon$. Lemma \ref{lemma:dichotomy2} then shows that
	for any face $F_i$ of $M$,
	$$\sum_j\int_{F_{ij}}\frac{N_j+\cos\theta_{ij}(g)\cdot N_i}{\sin\theta_{ij}(g)}=0.$$
	By Lemma \ref{lem:polyhedral-splitting}, $M$ is isometric to $Q\times L$, where $Q\subset\R^{n-2}$ is a convex Euclidean polyhedron locally isometric to $(P,g_{eu})$ and $L$ is a closed connected oriented surface. The corresponding face angles agree by \eqref{eq:all-face-angles}. Since $\Sc(g)=\sigma$, the Gauss curvature of $L$ is equal to $\sigma/2$. Consequently, $M$ is isometric to $Q\times\sph^2(\sqrt{2/\sigma})$.

	Conversely, projection onto the sphere factor is area nonincreasing and takes every nontrivial class for either systole to a nonzero multiple of the fundamental class. Thus a sphere fiber realizes both systoles.
	This finishes the proof.
\end{proof}

\bibliographystyle{plain}
\bibliography{scalar_mean.bib}
\end{document}